\documentclass[12pt,reqno,letterpaper]{amsart}
\usepackage{amssymb,mathrsfs,mathtools,palatino,eucal}
\usepackage[T1]{fontenc}
\usepackage{microtype}
\usepackage[hmargin=1in,vmargin=.93in,includeheadfoot]{geometry}
\usepackage{xcolor}
\usepackage{enumitem}
\definecolor{linkblue}{RGB}{30,62,102}
\usepackage{hyperref}
\hypersetup{colorlinks,linkcolor=blue,urlcolor=cyan,citecolor=red}
\hypersetup{pdftitle={The Frobenius homomorphism for hyper Yangians},
  pdfauthor={Hao Chang, Hongmei Hu, and Yue Hu}}
\allowdisplaybreaks[2]
\newcommand{\kk}{\Bbbk}
\newcommand{\Bin}{\operatorname{Bin}}

\newcommand{\Fr}{\operatorname{Fr}}
\numberwithin{equation}{section}
\newtheorem{theorem}{Theorem}[section]
\newtheorem{proposition}[theorem]{Proposition}
\newtheorem{lemma}[theorem]{Lemma}
\newtheorem{corollary}[theorem]{Corollary}
\newtheorem*{theorem*}{Theorem}
\newtheorem*{lemma*}{Lemma}
\newtheorem*{corollary*}{Corollary}
\theoremstyle{remark}
\newtheorem*{remark*}{Remark}
\theoremstyle{plain}

\title[The Frobenius homomorphism for hyper Yangians]{The Frobenius homomorphism for hyper Yangians}
\author[Hao Chang, Hongmei Hu, \lowercase{and} Yue Hu]{Hao Chang, Hongmei Hu, \lowercase{and} Yue Hu}
\address[H. Chang]{School of Mathematics and Statistics, Central China Normal University, Wuhan 430079, China}
\email{chang@ccnu.edu.cn}
\address[H. Hu]{Department of Mathematics, Shanghai Maritime University, Shanghai 201306, China}
\email{hmhu@shmtu.edu.cn}
\address[Y. Hu]{School of Mathematical Sciences, Beijing University of Posts and Telecommunications, Beijing 102206, China}
\email{huyue@bupt.edu.cn}
\date{}

\begin{document}

\begin{abstract}
Let \(\mathfrak g\) be a complex simple Lie algebra of classical type and let \(\Bbbk\) be an algebraically closed field of characteristic \(p>3\). We construct a surjective Frobenius homomorphism from the hyper Yangian of \(\mathfrak g\) to the corresponding current hyperalgebra and show that its kernel is the two sided ideal generated by the augmentation ideal of the small Yangian. 
\end{abstract}
\maketitle

\section{Introduction}

Let $\mathfrak g$ be a complex simple Lie algebra of classical
type with simple roots indexed by $I$, and let $\kk$ be an
algebraically closed field of characteristic $p>3$. In
\cite{SH,IF} we constructed a $\mathbb Z[1/2]$-form of
Drinfeld's Yangian $Y(\mathfrak g)$ \cite{D85} generated by
the divided powers of the positive and negative Drinfeld
generators. Its specialization to $\kk$ is called the
\emph{hyper Yangian} $\mathscr Y_\kk(\mathfrak g)$. The
subalgebra generated by the ordinary Drinfeld generators is
called the \emph{small Yangian} $y_\kk(\mathfrak g)$ and is
isomorphic to the restricted Yangian
\cite[Theorem~5.4]{IF}. In this paper we construct a Frobenius
homomorphism from $\mathscr Y_\kk(\mathfrak g)$ onto the
current hyperalgebra $\mathcal U_\kk(\mathfrak g[t])$ and
show that its kernel is the two sided ideal generated by
the augmentation ideal of $y_\kk(\mathfrak g)$.

Let $G$ be the split simply connected algebraic group over
$\mathbb F_p$ corresponding to $\mathfrak g$. The Frobenius
morphism of $G$ induces, on passing to distributions, the arithmetic Frobenius
homomorphism $\Fr_{\mathrm{fin}}$ of the \emph{hyperalgebra} 
$\mathcal U_\kk(\mathfrak g)$ \cite{JanG,GK}.  Its kernel is the ideal generated by the augmentation
ideal $u_\kk(\mathfrak g)_+$ of the restricted enveloping algebra $u_\kk(\mathfrak g)$. 
Thus $\Fr_{\mathrm{fin}}$ induces an isomorphism
\[
 \mathcal U_\kk(\mathfrak g)/
 \langle u_\kk(\mathfrak g)_+\rangle
 \xrightarrow{\sim}\mathcal U_\kk(\mathfrak g).
\]
Pullback by $\Fr_{\mathrm{fin}}$ gives the Frobenius twist
in Steinberg's tensor product theorem \cite{Stein,JanG}.

 For quantum groups at roots of unity, Lusztig
\cite{Lus,LusQG} constructed the quantum Frobenius homomorphism
from the specialization of his divided power form onto
$U(\mathfrak g)$. In this case the small quantum group $u_\varepsilon(\mathfrak g)$ plays the
role of $u_\kk(\mathfrak g)$, and  the quantum Frobenius
homomorphism induces an isomorphism
\[
 U_\varepsilon^{\mathrm{res}}(\mathfrak g)/
 \langle u_\varepsilon(\mathfrak g)_+\rangle
 \xrightarrow{\sim}U(\mathfrak g).
\]
Chari and Pressley \cite{CP}
determined the images of the divided powers of the Drinfeld
generators under the quantum Frobenius homomorphism for quantum
affine algebras and they proved a tensor product
theorem for finite-dimensional simple modules.

By \cite[Proposition~4.6 and Corollary~4.7]{IF}, the associated
graded algebra of $\mathscr Y_\kk(\mathfrak g)$ with respect to
the loop filtration is the \emph{current hyperalgebra} 
$\mathcal U_\kk(\mathfrak g[t])$ obtained from Garland's integral
form \cite{Gar}. The arithmetic Frobenius homomorphism of the
hyper loop algebra \cite[Section~1D]{JM} restricts to an
endomorphism $\Fr_{\mathrm{cur}}$ of $\mathcal U_\kk(\mathfrak g[t])$. For a Chevalley root vector $X$ and $r\geq0$, it maps
$(X\otimes t^r)^{(pn)}$ to $(X\otimes t^r)^{(n)}$ and annihilates
$(X\otimes t^r)^{(a)}$ if $p\nmid a$. We prove that the same rule on the root divided powers
defines a homomorphism from the hyper Yangian onto the
current hyperalgebra.

Write $E_{i,r}=E_i\otimes t^r$, $F_{i,r}=F_i\otimes t^r$ and
$H_{i,r}=H_i\otimes t^r$. We recall the Cartan series $Q_i(u)$
of \cite{IF} and $\Lambda_i(v)$ of \cite{Gar} in
Section~\ref{sec:preliminaries}. Our main result is the following.

\begin{theorem*}
There exists a unique $\kk$-algebra homomorphism
$\Fr_Y:\mathscr Y_\kk(\mathfrak g)\to
\mathcal U_\kk(\mathfrak g[t])$ such that, for $(x,X)=(e,E)$
or $(f,F)$,
\[
 \Fr_Y(x_{i,r}^{(a)})=
 \begin{cases}
 X_{i,r}^{(a/p)},&p\mid a,\\
 0,&p\nmid a,
 \end{cases}
 \qquad i\in I,\quad r,a\geq0.
\]
Its restriction to $\mathcal U_\kk(\mathfrak g)$ is the arithmetic
Frobenius homomorphism. Moreover, for each $i\in I$, we have
\[
 \Fr_Y(Q_i(u))=
 (1-u^{-(p-1)})^{H_{i,0}}\Lambda_i\bigl((u^p-u)^{-1}\bigr).
\]
The homomorphism $\Fr_Y$ induces an isomorphism of $\kk$-algebras
\[
 \mathscr Y_\kk(\mathfrak g)/
 \langle y_\kk(\mathfrak g)_+\rangle
 \xrightarrow{\sim}\mathcal U_\kk(\mathfrak g[t]).
\]
\end{theorem*}
It follows that the $\mathscr Y_\kk(\mathfrak g)$-modules
annihilated by $y_\kk(\mathfrak g)_+$ are precisely those obtained by
pullback from $\mathcal U_\kk(\mathfrak g[t])$.
If $V$ is a $\mathcal U_\kk(\mathfrak g[t])$-module with
highest weight polynomials $C_i(u)$, then the highest
weight polynomials of $\Fr_Y^*V$ are
\[
 D_i(u)=C_i(u^p-u),\qquad i\in I
\]
(see Proposition~\ref{prop:frobenius-simple-pullbacks}). The paper is organized as follows.
 \begin{itemize}[leftmargin=0.7cm]
\item In Section~\ref{sec:preliminaries}
we recall the integral forms of the current algebra and the Yangian,
their PBW bases and the two divided power identities used in the
proof of the main theorem.

\item In Section~\ref{sec:rank-one-Frobenius} we consider the case
$\mathfrak g=\mathfrak{sl}_2$. We first construct homomorphisms
on the positive, negative and Cartan parts. By the triangular
decomposition, these give a linear map $\mathsf F$ from the hyper
Yangian to the current hyperalgebra. The main difficulty is to
prove that $\mathsf F$ is an algebra homomorphism. Comparing
the identity for $e_0^{(a)}f_1^{(b)}$ in \cite[Theorem~3.3]{IF}
with Garland's identity, we prove in
Proposition~\ref{df:prop-basic-compatibility} that
\[
 \mathsf F(e_0^{(a)}f_1^{(b)})
 =\mathsf F(e_0^{(a)})\mathsf F(f_1^{(b)})
 \qquad(a,b\geq0).
\]
Using the automorphisms of the Yangian in
\cite[Proposition~2.4]{IF} and the commutation relations with the
Cartan generators, we prove the corresponding identity for
$e_r^{(a)}f_s^{(b)}$, which
establishes the multiplicativity of $\mathsf F$.

\item In Section~\ref{sec:classical-Frobenius} we treat the general case.
We first show that the homomorphisms obtained in rank one
extend to a homomorphism on the positive part of
$\mathscr Y_\kk(\mathfrak g)$
(Proposition~\ref{classical:positive-map}). To this end, we
prove by induction on the height of the weight that every
homogeneous relation among the $e_{i,r}^{(a)}$ is preserved. 
The corresponding result for the negative part follows by
applying the anti-involution $\tau$. Using the triangular
decomposition and an argument similar to that of Mathieu
\cite[proof of Lemma~1.3]{Mathieu}, we obtain the homomorphism
$\Fr_Y$ on the whole algebra. We determine its kernel by
comparing PBW bases and conclude with a description of the
highest weight polynomials of Frobenius pullbacks.
\end{itemize}

\section{Preliminaries}
\label{sec:preliminaries}

Throughout the paper, we take $R=\mathbb Z[1/2]$ and let
$\kk$ be an algebraically closed field of characteristic $p>3$. Let
$\mathfrak g$ be a complex simple Lie algebra of classical type,
$\mathfrak h$ a Cartan subalgebra, $\Delta^+$ a system of
positive roots and $\alpha_i$, $i\in I=\{1,\ldots,\ell\}$,
the simple roots. We write $Q=\bigoplus_{i\in I}\mathbb Z\alpha_i$
for the root lattice and $Q^+=\sum_{i\in I}\mathbb Z_{\geq0}\alpha_i$.
As in \cite[Section~2.1]{SH}, we take
\[
 a_{ij}=\frac{2(\alpha_i,\alpha_j)}{(\alpha_i,\alpha_i)},\qquad
 d_i=(\alpha_i,\alpha_i)/2,\qquad d_i a_{ij}=d_j a_{ji}.
\]
All the $d_i$ are equal to $1$ except for $d_\ell=1/2$ in type
$B_\ell$ and $d_\ell=2$ in type $C_\ell$. In particular, each $d_i$ is a unit in $R$ and has image
in $\mathbb F_p^\times\subseteq\kk$.

Choose Chevalley root vectors $E_\beta,F_\beta$,
$\beta\in\Delta^+$, such that $[E_\beta,F_\beta]=H_\beta$
and $\tau(E_\beta)=F_\beta$, where $\tau$ is the Chevalley
anti-involution fixing $\mathfrak h$ pointwise. At the simple
roots we write $E_i,F_i,H_i$. We form the divided powers
$x^{(n)}=x^n/n!$ and the binomial coefficients
$\binom{x}{n}=x(x-1)\cdots(x-n+1)/n!$ in characteristic
zero and use the same notation for their images after
specialization.

\subsection{Hyperalgebras of $\mathfrak g$ and $\mathfrak g[t]$}
\label{pre:subsec-kostant}

Kostant's $\mathbb Z$-form of $U(\mathfrak g)$ is the
$\mathbb Z$-subalgebra generated by $E_i^{(n)}$ and $F_i^{(n)}$
for $i\in I$ and $n\geq1$. We denote its extension of scalars
to $R$ by $U_R(\mathfrak g)$. By Kostant's PBW theorem
\cite{Kos}, \cite[Theorem~1.2]{JM}, the ordered products
\[
 \prod_{\beta\in\Delta^+}^{\longleftarrow}F_\beta^{(a_\beta)}
 \ \prod_{i\in I}\binom{H_i}{b_i}
 \ \prod_{\beta\in\Delta^+}^{\longrightarrow}E_\beta^{(c_\beta)}
\]
form an $R$-basis of $U_R(\mathfrak g)$. The right arrow indicates a fixed order on $\Delta^+$
and the left arrow the reverse order. Here and below,
the PBW exponents are nonnegative integers, only finitely
many of which are nonzero.

Specializing to $\kk$ gives the \emph{hyperalgebra}
$\mathcal U_\kk(\mathfrak g)=\kk\otimes_R U_R(\mathfrak g)$.
The arithmetic Frobenius homomorphism $\Fr_{\mathrm{fin}}$ of
$\mathcal U_\kk(\mathfrak g)$ is given by
\begin{equation}\label{pre:eq-finite-frobenius}
 \Fr_{\mathrm{fin}}(X^{(n)})=
 \begin{cases}
 X^{(n/p)},&p\mid n,\\
 0,&p\nmid n,
 \end{cases}
 \qquad
 \Fr_{\mathrm{fin}}\!\left(\binom{H_i}{n}\right)=
 \begin{cases}
 \binom{H_i}{n/p},&p\mid n,\\
 0,&p\nmid n,
 \end{cases}
\end{equation}
where $X=E_\beta,F_\beta$, $\beta\in\Delta^+$, $i\in I$ and
$n\geq0$ \cite[Section~1.1]{GK}.
For the construction in the more general setting of Kac--Moody algebras,
see \cite[Lemma~1.3]{Mathieu}.

We recall the corresponding results for the current algebra
$\mathfrak g[t]=\mathfrak g\otimes\mathbb C[t]$. Write
\[
 X_{\beta,r}=X_\beta\otimes t^r\quad(X=E,F),\qquad
 H_{i,r}=H_i\otimes t^r,\qquad
 \tau(x\otimes t^r)=\tau(x)\otimes t^r,
\]
where $r\geq0$, and put $X_{i,r}=X_{\alpha_i,r}$. Let
$U_{\mathbb Z}(L\mathfrak g)$ be the image of Garland's
integral form \cite{Gar} in the enveloping algebra of the
loop algebra $L\mathfrak g=\mathfrak g\otimes\mathbb C[t,t^{-1}]$.
Following \cite[Section~4.2]{IF}, put
\[
 U_{\mathbb Z}(\mathfrak g[t])
 =U_{\mathbb Z}(L\mathfrak g)\cap U(\mathfrak g[t]),\qquad
 U_R(\mathfrak g[t])
 =R\otimes_{\mathbb Z}U_{\mathbb Z}(\mathfrak g[t]).
\]
The corresponding \emph{current hyperalgebra} is
$\mathcal U_\kk(\mathfrak g[t])=\kk\otimes_R U_R(\mathfrak g[t])$.
We regard $U_R(\mathfrak g)$ as a subalgebra of $U_R(\mathfrak g[t])$
via $x\mapsto x\otimes1$.  For each $i\in I$, define \(\Lambda_{i,m}\), \(m\geq1\), by Garland's generating series

\begin{equation}\label{eq:Garland-series}
 \Lambda_i(v)=\sum_{m\geq0}\Lambda_{i,m}v^m
 =\exp\left(-\sum_{r\geq1}\frac{H_{i,r}}r v^r\right).
\end{equation}

We order the root vectors of the current algebra and the
Yangian in the same way. Following \cite[(2.11)]{SH},
we order $\Delta^+$ lexicographically by the standard
Lyndon words and set, as in \cite[(2.10)]{IF},
\[
 (\beta,r)<(\gamma,s)
 \quad\Longleftrightarrow\quad
 \beta<\gamma\quad\text{or}\quad(\beta=\gamma\ \text{and}\ r>s).
\]
By Garland's PBW theorem \cite[Theorem~5.8]{Gar}, in the form
for the current algebra given in \cite[(4.12)--(4.13)]{IF},
the products
\begin{equation}\label{pre:eq-current-pbw}
 \prod_{\beta,r}^{\longleftarrow} F_{\beta,r}^{(a_{\beta,r})}
 \ \prod_{i\in I}\binom{H_{i,0}}{b_i}
 \ \prod_{i\in I,\,m\geq1}\Lambda_{i,m}^{c_{i,m}}
 \ \prod_{\beta,r}^{\longrightarrow} E_{\beta,r}^{(d_{\beta,r})}
\end{equation}
with $\beta\in\Delta^+$ and $r\geq0$ form an $R$-basis of
$U_R(\mathfrak g[t])$. We denote the negative, Cartan and
positive parts after specialization by
$\mathcal U_\kk^<(\mathfrak g[t])$,
$\mathcal U_\kk^0(\mathfrak g[t])$ and
$\mathcal U_\kk^>(\mathfrak g[t])$, respectively.
Multiplication identifies their tensor product, in this order,
with $\mathcal U_\kk(\mathfrak g[t])$.

The arithmetic Frobenius of the hyper loop algebra
\cite[Section~1D, p.~379]{JM} restricts to an endomorphism
$\Fr_{\mathrm{cur}}$ of $\mathcal U_\kk(\mathfrak g[t])$.
Its restriction to \(\mathcal U_\kk(\mathfrak g)\) is \(\Fr_{\mathrm{fin}}\) and satisfies
\begin{equation}\label{pre:eq-current-frobenius}
 \Fr_{\mathrm{cur}}(X_{\beta,r}^{(n)})=
 \begin{cases}X_{\beta,r}^{(n/p)},&p\mid n,\\0,&p\nmid n,\end{cases}
 \qquad
 \Fr_{\mathrm{cur}}(\Lambda_{i,m})=
 \begin{cases}\Lambda_{i,m/p},&p\mid m,\\0,&p\nmid m,\end{cases}
\end{equation}
where $X=E,F$, $\beta\in\Delta^+$, $i\in I$ and $r,n,m\geq0$.

\subsection{The Yangian and its integral form}
\label{pre:subsec-yangian}

In Drinfeld's presentation the Yangian $Y(\mathfrak g)$ is the
$\mathbb C$-algebra generated by the elements $e_{i,r}$, $f_{i,r}$
and $h_{i,r}$, where $i\in I$ and $r\geq0$. Write $x_{i,r}^+=e_{i,r}$
and $x_{i,r}^-=f_{i,r}$. In the conventions of \cite[Section~2.1]{IF}
the defining relations are
\begin{align}
 [h_{i,r},h_{j,s}]&=0,
 \label{pre:eq-drinfeld-hh}\\
 [e_{i,r},f_{j,s}]&=\delta_{ij}h_{i,r+s},
 \label{eq:drinfeld-ef}\\
 [h_{i,0},x_{j,s}^{\pm}]&=\pm a_{ij}x_{j,s}^{\pm},
 \label{eq:drinfeld-weight}\\
 [h_{i,r+1},x_{j,s}^{\pm}]
 -[h_{i,r},x_{j,s+1}^{\pm}]
 &=\pm\frac{d_i a_{ij}}2
       (h_{i,r}x_{j,s}^{\pm}+x_{j,s}^{\pm}h_{i,r}),
 \label{eq:drinfeld-hx}\\
 [x_{i,r+1}^{\pm},x_{j,s}^{\pm}]
 -[x_{i,r}^{\pm},x_{j,s+1}^{\pm}]
 &=\pm\frac{d_i a_{ij}}2
       (x_{i,r}^{\pm}x_{j,s}^{\pm}
        +x_{j,s}^{\pm}x_{i,r}^{\pm}),
 \label{eq:drinfeld-xx}
\end{align}
and, for $i\ne j$ and $m=1-a_{ij}$,
\begin{equation}\label{eq:prelim-serre}
 \sum_{\sigma\in\mathfrak S_m}
 [x_{i,r_{\sigma(1)}}^\pm,
  [x_{i,r_{\sigma(2)}}^\pm,\ldots,
   [x_{i,r_{\sigma(m)}}^\pm,x_{j,s}^\pm]\cdots]]=0,
\end{equation}
where $r,s,r_1,\ldots,r_m\geq0$. We identify the subalgebra generated by $e_{i,0}, f_{i,0}, h_{i,0}$ with $U(\mathfrak g)$ via $e_{i,0}=E_i$,
$f_{i,0}=F_i$ and $h_{i,0}=H_i$. The anti-involution $\tau$
extends to $Y(\mathfrak g)$ by $\tau(e_{i,r})=f_{i,r}$ and
$\tau(h_{i,r})=h_{i,r}$. We denote the negative, Cartan and
positive parts by $Y^<(\mathfrak g)$, $Y^0(\mathfrak g)$ and
$Y^>(\mathfrak g)$, respectively.

The integral form of $Y(\mathfrak g)$ introduced in
\cite{SH,IF} is the $R$-subalgebra
\[
 \mathcal Y_R(\mathfrak g)
 =R\langle e_{i,r}^{(n)},f_{i,r}^{(n)}
       \mid i\in I,\ r\geq0,\ n\geq1\rangle.
\]
We denote by $\mathcal Y_R^>(\mathfrak g)$ and
$\mathcal Y_R^<(\mathfrak g)$ the subalgebras generated by the
$e_{i,r}^{(n)}$ and by the $f_{i,r}^{(n)}$, respectively.

We use the Lyndon root vectors $e_{\beta,r}$ of
\cite[(2.15)--(2.17)]{SH}, normalized by units of $R$
independent of $r$ so that $e_{\beta,0}=E_\beta$, and set
$f_{\beta,r}=\tau(e_{\beta,r})$. By \cite[Theorem~3.8]{SH}, the ordered products of the
$e_{\beta,r}^{(n)}$ form an $R$-basis of
$\mathcal Y_R^>(\mathfrak g)$. Applying $\tau$ gives
the corresponding basis of $\mathcal Y_R^<(\mathfrak g)$,
with the order of the factors reversed as in
\eqref{pre:eq-current-pbw}.

The Yangian analogue of Garland's series $\Lambda_i(v)$
is the series $Q_i(u)$ introduced in \cite{IF}. For $i\in I$, write
\[
 H_i(u)=1+d_i\sum_{r\geq0}h_{i,r}u^{-r-1},\qquad
 Q_i(u)=\sum_{m\geq0}P_{i,m}u^{-m},\qquad P_{i,0}=1,
\]
where $Q_i(u)$ is uniquely determined in characteristic zero by
\begin{equation}\label{eq:Q-difference}
 (1+d_i/u)^{h_{i,0}}Q_i(u+d_i)=H_i(u)Q_i(u).
\end{equation}
By \cite[Section~4.1]{IF}, all $P_{i,m}$ belong to
$\mathcal Y_R(\mathfrak g)$. Put
\[
 \mathcal H_R=R\left[\binom{h_{i,0}}b,P_{i,m}\mid
           i\in I,\ b\geq0,\ m\geq1\right].
\]

\begin{theorem}\label{thm:input}
\textup{\cite[Proposition~4.3 and Theorem~4.5]{IF}}
\begin{enumerate}
\item The Cartan part satisfies
\[
 \mathcal H_R\mathcal Y_R^{>}(\mathfrak g)
   =\mathcal Y_R^{>}(\mathfrak g)\mathcal H_R,\qquad
 \mathcal H_R\mathcal Y_R^{<}(\mathfrak g)
   =\mathcal Y_R^{<}(\mathfrak g)\mathcal H_R.
\]

\item Multiplication induces an isomorphism of $R$-modules
\[
 \mathcal Y_R^{<}(\mathfrak g)\otimes_R\mathcal H_R
       \otimes_R\mathcal Y_R^{>}(\mathfrak g)
 \xrightarrow{\sim}\mathcal Y_R(\mathfrak g).
\]
An $R$-basis of $\mathcal Y_R(\mathfrak g)$ is given by
\begin{equation}\label{pre:eq-yangian-pbw}
 \prod_{\beta,r}^{\longleftarrow} f_{\beta,r}^{(a_{\beta,r})}
 \ \prod_{i\in I}\binom{h_{i,0}}{b_i}
 \ \prod_{i\in I,\,m\geq1}P_{i,m}^{c_{i,m}}
 \ \prod_{\beta,r}^{\longrightarrow} e_{\beta,r}^{(d_{\beta,r})}.
\end{equation}
\end{enumerate}
\end{theorem}

In particular, the Cartan parts of $U_R(\mathfrak g[t])$ and
$\mathcal Y_R(\mathfrak g)$ are polynomial algebras over the
respective algebras of binomial coefficients, with generators
$\Lambda_{i,m}$ and $P_{i,m}$, $i\in I$, $m\geq1$.

\subsection{The basic identities in rank one}
\label{pre:subsec-basic-identity}

Let $\mathfrak g=\mathfrak{sl}_2$. We write $E_r,F_r,H_r$ for
$E_{1,r},F_{1,r},H_{1,r}$ and
$\Lambda(v)=\sum_{m\geq0}\Lambda_m v^m$
for Garland's series \eqref{eq:Garland-series}. Put
\[
 E_{\rm cur}(v)=\sum_{r\geq0}E_rv^{-r},\qquad
 F_{\rm cur}(v)=\sum_{r\geq0}F_{r+1}v^{-r}.
\]
Since the $E_r$ commute with one another, the multinomial
formula gives
\[
 E_{\rm cur}(v)^{(n)}
 =\sum_{\substack{n_0,n_1,\ldots\geq0\\
                   \sum_r n_r=n}}
   \left(\prod_{r\geq0}E_r^{(n_r)}\right)
   v^{-\sum_r rn_r},
\]
and similarly for $F_{\rm cur}(v)^{(n)}$. Thus the coefficients
of both series of divided powers belong to the integral form. We write $[v^{-t}]A(v)$ for the coefficient of $v^{-t}$
in $A(v)$. For $a,b\geq0$, Garland's identity \cite[Lemma~7.5]{Gar} reads
\begin{equation}\label{df:eq-current-basic}
 E_0^{(a)}F_1^{(b)}
 =\sum_{t=0}^{\min(a,b)}(-1)^t[v^{-t}]
 \left(
 F_{\rm cur}(v)^{(b-t)}
 \Lambda(v^{-1})
 E_{\rm cur}(v)^{(a-t)}
 \right).
\end{equation}

In $Y(\mathfrak{sl}_2)$ we write $e_r,f_r,h_r$ for
$e_{1,r},f_{1,r},h_{1,r}$ and $H(u),Q(u),P_m$ for
$H_1(u),Q_1(u),P_{1,m}$. The Yangian analogue of Garland's identity involves the series
$B_x(u)$ of \cite[Lemma~2.3]{IF}. Let $x$ be an indeterminate and put
\[
 \Bin_{\mathbb Z}(x)=
 \bigoplus_{b\geq0}\mathbb Z\binom{x}{b}\subseteq\mathbb Q[x],
 \qquad
 \Bin_A(x)=A\otimes_{\mathbb Z}\Bin_{\mathbb Z}(x)
 \quad(A=R,\kk).
\]
By Vandermonde's identity these algebras are stable under
$x\mapsto x+c$ for $c\in\mathbb Z$. Recall from
\cite[Lemma~2.3]{IF} that the series
$B_x(u)\in\Bin_{\mathbb Z}(x)[[u^{-1}]]$ is determined by
\begin{equation}\label{eq:B-shift}
 B_0(u)=1,\qquad B_{x+1}(u)=(1+x/u)B_x(u).
\end{equation}
For $N\geq0$ this gives
\[
 B_N(u)=\prod_{j=0}^{N-1}(1+j/u),\qquad
 B_{-N}(u)^{-1}=\prod_{j=1}^{N}(1-j/u).
\]
Since $B_x(u)$ has constant term $1$, the coefficients of
$B_{h_0+c}(u)^{\pm1}$ belong to $\Bin_R(h_0)$ for all
$c\in\mathbb Z$. Put
\[
 E(u)=\sum_{r\geq0}e_ru^{-r},\qquad
 F(u)=\sum_{r\geq0}f_{r+1}u^{-r}.
\]
By \cite[Corollary~2.5]{IF}, the coefficients of the divided
powers of $E(u)$ and $F(u)$ belong to
$\mathcal Y_R(\mathfrak{sl}_2)$. The basic identity of
\cite[Theorem~3.3, (3.6)]{IF} gives, for $a,b\geq0$,
\begin{equation}\label{eq:basic}
 e_0^{(a)}f_1^{(b)}
 =\sum_{t=0}^{\min(a,b)}(-1)^t[u^{-t}]
 \left(
 F(u)^{(b-t)}
 \frac{Q(u)}{B_{h_0-a-b+t+1}(u)}
 E(u)^{(a-t)}
 \right).
\end{equation}
Both \eqref{df:eq-current-basic} and \eqref{eq:basic} hold
over $R$ and hence after specialization.

\subsection{The hyper Yangian and the small Yangian}
\label{pre:subsec-specialization}

We return to arbitrary classical type. Put
\[
 \mathscr Y_\kk(\mathfrak g)=\kk\otimes_R\mathcal Y_R(\mathfrak g),
 \qquad
 \mathscr H_\kk=\kk\otimes_R\mathcal H_R.
\]
We call $\mathscr Y_\kk(\mathfrak g)$ the \emph{hyper Yangian}.
By Theorem~\ref{thm:input}, multiplication induces an
isomorphism of $\kk$-vector spaces
\[
 \mathscr Y_\kk^<(\mathfrak g)\otimes_\kk\mathscr H_\kk
 \otimes_\kk\mathscr Y_\kk^>(\mathfrak g)
 \xrightarrow{\sim}\mathscr Y_\kk(\mathfrak g).
\]
The divided powers \(e_{i,0}^{(n)}\) and \(f_{i,0}^{(n)}\), \(i\in I\), \(n\geq1\), generate a copy of 
$\mathcal U_\kk(\mathfrak g)$ in $\mathscr Y_\kk(\mathfrak g)$.
Both $\mathscr Y_\kk(\mathfrak g)$ and
$\mathcal U_\kk(\mathfrak g[t])$ inherit the $Q$-grading of
their integral forms. The Cartan parts have weight zero and
$e_{\beta,r}^{(n)},E_{\beta,r}^{(n)}$ have weight $n\beta$,
while $f_{\beta,r}^{(n)},F_{\beta,r}^{(n)}$ have weight
$-n\beta$.

The subalgebra generated by the divided powers of order one
is the \emph{small Yangian}. Since $h_{i,r}=[e_{i,r},f_{i,0}]$,
we have
\[
 y_\kk(\mathfrak g)=
 \kk\langle e_{i,r},f_{i,r},h_{i,r}\mid i\in I,\ r\geq0\rangle
 \subseteq\mathscr Y_\kk(\mathfrak g).
\]
By \cite[Theorem~5.4, (5.6) and Corollary~5.5]{IF}, the small
Yangian is isomorphic to the restricted Yangian and has
$\kk$-basis
\begin{equation}\label{pre:eq-small-pbw}
 \prod_{\beta,r}^{\longleftarrow} f_{\beta,r}^{a_{\beta,r}}
 \quad\prod_{i,\,r\geq0} h_{i,r}^{b_{i,r}}
 \quad\prod_{\beta,r}^{\longrightarrow} e_{\beta,r}^{c_{\beta,r}},
 \qquad 0\leq a_{\beta,r},b_{i,r},c_{\beta,r}<p.
\end{equation}

Let $y_+$ denote the augmentation ideal of $y_\kk(\mathfrak g)$
and put
\begin{equation}\label{eq:quotient}
 J=\mathscr Y_\kk(\mathfrak g)\,y_+\,\mathscr Y_\kk(\mathfrak g),
 \qquad
 \mathcal C_\kk(\mathfrak g)=\mathscr Y_\kk(\mathfrak g)/J.
\end{equation}
Let $\pi$ be the quotient map. The ideal $J$ is generated
by the $e_{i,r},f_{i,r}$ and $h_{i,r}$, $i\in I$, $r\geq0$.

\section{The Frobenius homomorphism in rank one}
\label{sec:rank-one-Frobenius}

Throughout this section $\mathfrak g=\mathfrak{sl}_2$. We use the
notation of Section~\ref{pre:subsec-basic-identity} and put
\[
 \mathscr Y=\mathscr Y_\kk(\mathfrak{sl}_2),\qquad
 \mathcal U=\mathcal U_\kk(\mathfrak{sl}_2[t]).
\]
Let $\mathscr H$ and $\mathcal T$ be the Cartan parts of
$\mathscr Y$ and $\mathcal U$, respectively. Write
\begin{equation}\label{df:eq-Gw}
 G(u)=1-u^{-(p-1)},\qquad w=u^p-u=u^pG(u).
\end{equation}
We interpret $G(u)^{H_0}$ as the binomial series
$\sum_{b\geq0}(-1)^b\binom{H_0}{b}u^{-(p-1)b}$.

\begin{theorem}\label{thm:rank-one-Frobenius}
There exists a unique $\kk$-algebra homomorphism
$\Fr_Y:\mathscr Y\longrightarrow\mathcal U$
such that, for all $r,n\geq0$,
\begin{equation}\label{eq:Frobenius-roots}
 \Fr_Y(e_r^{(n)})=
 \begin{cases}
 E_r^{(n/p)},&p\mid n,\\
 0,&p\nmid n,
 \end{cases}
 \qquad
 \Fr_Y(f_r^{(n)})=
 \begin{cases}
 F_r^{(n/p)},&p\mid n,\\
 0,&p\nmid n.
 \end{cases}
\end{equation}
On the Cartan part we have, for $b\geq0$,
\begin{align}
 \Fr_Y\left(\binom{h_0}{b}\right)
 &=
 \begin{cases}
 \binom{H_0}{b/p},&p\mid b,\\
 0,&p\nmid b,
 \end{cases}
 \label{eq:Frobenius-binomial}\\
 \Fr_Y(Q(u))
 &=G(u)^{H_0}\Lambda(w^{-1}).
 \label{eq:Frobenius-Q}
\end{align}
The homomorphism $\Fr_Y$ is surjective with kernel $J$ and
induces an isomorphism $\mathcal C_\kk(\mathfrak{sl}_2)
\simeq\mathcal U$.
\end{theorem}

We first define $\Fr_Y$ on the positive, negative and
Cartan parts separately. Comparing \eqref{eq:basic} with
\eqref{df:eq-current-basic}, we prove multiplicativity
for the products $e_0^{(a)}f_1^{(b)}$ and then extend
the result to arbitrary current indices.

\subsection{The positive and negative parts}
\label{df:subsec-positive-negative}

By Theorem~\ref{thm:input}, the ordered monomials
\begin{equation}\label{df:eq-pbw-orders}
 e_M^{(n_M)}\cdots e_0^{(n_0)},\qquad
 f_0^{(m_0)}\cdots f_M^{(m_M)}
\end{equation}
form bases of $\mathscr Y^>$ and $\mathscr Y^<$,
respectively. We use the same orders for the
corresponding bases of $\mathcal U^>$ and $\mathcal U^<$.
Define the surjective linear map
$\mathsf F^+:\mathscr Y^>\to\mathcal U^>$ by
\begin{equation}\label{df:eq-positive-linear}
 \mathsf F^+(e_M^{(n_M)}\cdots e_0^{(n_0)})
 =
 \begin{cases}
 E_M^{(n_M/p)}\cdots E_0^{(n_0/p)},
     &p\mid n_r\text{ for all }r,\\
 0,&\text{otherwise}.
 \end{cases}
\end{equation}

\begin{lemma}\label{df:lem-divided-cartier}
For $r_1\geq\cdots\geq r_l$ and $a_1,\ldots,a_l\geq0$ we have
\begin{equation}\label{df:eq-weak-order}
 \mathsf F^+(e_{r_1}^{(a_1)}\cdots e_{r_l}^{(a_l)})
 =\mathsf F^+(e_{r_1}^{(a_1)})\cdots\mathsf F^+(e_{r_l}^{(a_l)}).
\end{equation}
\end{lemma}

\begin{proof}
It suffices to consider two consecutive factors with the same
current index. We have
$e_r^{(a)}e_r^{(b)}=\binom{a+b}{a}e_r^{(a+b)}$. If
$p\nmid a+b$, both $\mathsf F^+(e_r^{(a)}e_r^{(b)})$ and
$\mathsf F^+(e_r^{(a)})\mathsf F^+(e_r^{(b)})$ vanish.
If $a+b=pM$, we have
$\mathsf F^+(e_r^{(a)}e_r^{(b)})=\binom{pM}{a}E_r^{(M)}$.
Comparing coefficients in $(1+v)^{pM}=(1+v^p)^M$ gives
\begin{equation}\label{eq:Lucas-p-multiple}
 \binom{pM}{a}=
 \begin{cases}
   \binom M{a/p},&p\mid a,\\
   0,&p\nmid a.
 \end{cases}
\end{equation}
Hence $\binom{pM}{a}E_r^{(M)}$ is precisely
$\mathsf F^+(e_r^{(a)})\mathsf F^+(e_r^{(b)})$.
\end{proof}

Since $e_0^{(n)}$ occurs last in the PBW order,
Lemma~\ref{df:lem-divided-cartier} gives
\begin{equation}\label{df:eq-right-zero}
 \mathsf F^+(be_0^{(n)})
 =\mathsf F^+(b)\mathsf F^+(e_0^{(n)})
 \qquad(b\in\mathscr Y^>,\ n\geq0).
\end{equation}
To obtain the analogue of \eqref{df:eq-right-zero} for
$e_r^{(n)}$, $r>0$, we use the automorphisms introduced
in \cite[Proposition~2.4]{IF}
(cf.\ \cite[Proposition~4.1]{Zhang}).
For $c\in R$, let $\Phi_{c,z}$ be the continuous
$\mathbb C[[z]]$-algebra automorphism of
$Y(\mathfrak{sl}_2)[[z]]$ given by
\begin{equation}\label{df:eq-Phi}
 \begin{aligned}
 \Phi_{c,z}(e_r)&=(1-cz)e_r-ze_{r+1},\\
 \Phi_{c,z}(f_r)&=(1-z(S+c))^{-1}f_r,\\
 \Phi_{c,z}(h_r)&=h_r,
 \end{aligned}
\end{equation}
where $S$ denotes the shift of the current index, and
the inverse of $1-z(S+c)$ is expanded as a formal
power series in $z$.
The inverse of $\Phi_{c,z}$ acts on the $e_r$ by
$(1-z(S+c))^{-1}$ and on the $f_r$ by $1-z(S+c)$, and fixes
the $h_r$. Thus
\begin{equation}\label{df:eq-Phi-tau}
 \tau\Phi_{c,z}\tau=\Phi_{c,z}^{-1}.
\end{equation}
By \cite[Proposition~2.4, (2.27)]{IF}, $\Phi_{c,z}$ and its inverse
preserve the positive and negative parts of the integral form
coefficientwise. Since they fix the Cartan part, they also preserve
the full integral form.

For $x=e_r$, $y=e_{r+1}$ and central $\alpha,\beta$, applying
$\tau$ to \cite[(2.28)]{IF} gives
\begin{equation}\label{df:eq-descending-binomial}
 (\alpha x+\beta y)^{(n)}
 =\sum_{j=0}^n \beta^{n-j}
   \prod_{q=0}^{j-1}(\alpha-q\beta)
   y^{(n-j)}x^{(j)}.
\end{equation}
After specialization, we retain the notation $\Phi_{c,z}$
for the induced automorphisms of $\mathscr Y[[z]]$,
where $c\in\mathbb F_p$. By \eqref{df:eq-descending-binomial}
with $\alpha=1-cz$ and $\beta=-z$, we have
\begin{equation}\label{df:eq-block-expansion}
 \Phi_{c,z}(e_r^{(n)})
 =\sum_{j=0}^n(-z)^{n-j}a_{j,c}(z)
       e_{r+1}^{(n-j)}e_r^{(j)},
 \qquad
 a_{j,c}(z)=\prod_{q=0}^{j-1}(1+(q-c)z).
\end{equation}
Since $\deg a_{j,0}(z)\leq j-1$ for $j\geq1$, we obtain
\begin{equation}\label{df:eq-positive-highest-coefficient}
 [z^n]\Phi_{0,z}(e_r^{(n)})=(-1)^ne_{r+1}^{(n)}.
\end{equation}
For every $c\in\mathbb F_p$ we have
$a_{p,c}(z)=\prod_{a\in\mathbb F_p}(1+az)=1-z^{p-1}$.
Taking $n=p$ in \eqref{df:eq-block-expansion} and applying
\eqref{df:eq-positive-linear} gives
\[
 \mathsf F^+\bigl(\Phi_{c,z}(e_r^{(p)})\bigr)
 =(1-z^{p-1})E_r-z^pE_{r+1}.
\]

We define a similar automorphism for the current algebra.
Put $g(z)=1-z^{p-1}$ and $SX_r=X_{r+1}$ for $X=E,F$.
In characteristic zero, set
\begin{equation}\label{df:eq-current-automorphism}
 A_z(E_r)=(g(z)-z^pS)E_r,\qquad
 A_z(F_r)=(g(z)-z^pS)^{-1}F_r,\qquad
 A_z(H_r)=H_r.
\end{equation}
It is readily checked that these assignments preserve
the defining relations of $\mathfrak{sl}_2[t]$ and hence
define a continuous $\mathbb C[[z]]$-algebra automorphism
of $U(\mathfrak{sl}_2[t])[[z]]$ with inverse $\tau A_z\tau$. We have
\begin{equation}\label{df:eq-Aplus}
 A_z(E_r^{(n)})=\sum_{a+b=n}g(z)^a(-z^p)^b
 E_r^{(a)}E_{r+1}^{(b)},\qquad
 A_z(F_r)=\sum_{j\geq0}\frac{z^{pj}}{g(z)^{j+1}}F_{r+j}.
\end{equation}
Since the $F_{r+j}$ commute and $g(z)^{-1}\in\mathbb Z[[z]]$,
the multinomial formula gives the integrality of the coefficients
of $A_z(F_r^{(n)})$. Moreover, $A_z$ fixes each $\binom{H_0}b$
and $\Lambda_m$. Thus $A_z$ and its inverse preserve the integral
form coefficientwise. We use the same notation for the induced
automorphism of $\mathcal U[[z]]$ after specialization.

\begin{lemma}\label{df:lem-one-sided-equivariance}
For every $c\in\mathbb F_p$, one has
\begin{equation}\label{df:eq-one-sided-equivariance}
 \mathsf F^+\Phi_{c,z}=A_z\mathsf F^+
\end{equation}
on $\mathscr Y^>[[z]]$.
\end{lemma}

\begin{proof}
We first verify \eqref{df:eq-one-sided-equivariance} on
$e_r^{(n)}$. By \eqref{df:eq-block-expansion} and
\eqref{df:eq-positive-linear}, only the terms with
$p\mid j$ and $p\mid n-j$ can contribute. Thus both sides
vanish if $p\nmid n$. If $n=pN$, then
$a_{pJ,c}(z)=a_{p,c}(z)^J=g(z)^J$, and hence
\[
 \mathsf F^+\Phi_{c,z}(e_r^{(pN)})
 =\sum_{J+K=N}g(z)^J(-z^p)^K E_{r+1}^{(K)}E_r^{(J)}
 =A_z(E_r^{(N)})
\]
by \eqref{df:eq-Aplus}.

Now let $v=e_M^{(n_M)}\cdots e_0^{(n_0)}$ be a PBW monomial.
By \eqref{df:eq-block-expansion}, each term in the expansion
of $\Phi_{c,z}(v)$ has weakly decreasing indices. Thus
Lemma~\ref{df:lem-divided-cartier} and the preceding calculation
give
\[
 \begin{aligned}
 \mathsf F^+\Phi_{c,z}(v)
 &=\mathsf F^+\Phi_{c,z}(e_M^{(n_M)})\cdots
   \mathsf F^+\Phi_{c,z}(e_0^{(n_0)})\\
 &=A_z\bigl(\mathsf F^+(e_M^{(n_M)})\cdots
   \mathsf F^+(e_0^{(n_0)})\bigr)
 =A_z\mathsf F^+(v).
 \end{aligned}
\]
The assertion follows by linearity.
\end{proof}

\begin{proposition}\label{df:prop-one-sided-homomorphism}
The map $\mathsf F^+$ is an algebra homomorphism.
\end{proposition}

\begin{proof}
Since the divided powers $e_r^{(n)}$ generate $\mathscr Y^>$,
it suffices to show that
\begin{equation}\label{df:eq-right-positive}
 \mathsf F^+(be_r^{(n)})
 =\mathsf F^+(b)\mathsf F^+(e_r^{(n)})
 \qquad(b\in\mathscr Y^>,\ r,n\geq0).
\end{equation}
We proceed by induction on $r$. The case $r=0$ follows
from \eqref{df:eq-right-zero}.

Suppose that \eqref{df:eq-right-positive} holds for $r$.
For $b\in\mathscr Y^>$, applying the induction hypothesis
to each coefficient of
$\Phi_{0,z}^{-1}(b)\in\mathscr Y^>[[z]]$ gives
\[
 \mathsf F^+\bigl(\Phi_{0,z}^{-1}(b)e_r^{(n)}\bigr)
 =\mathsf F^+\bigl(\Phi_{0,z}^{-1}(b)\bigr)
  \mathsf F^+(e_r^{(n)}).
\]
Applying $A_z$ to both sides and using
Lemma~\ref{df:lem-one-sided-equivariance}, we obtain
\[
 \mathsf F^+\bigl(b\Phi_{0,z}(e_r^{(n)})\bigr)
 =\mathsf F^+(b)\mathsf F^+\bigl(\Phi_{0,z}(e_r^{(n)})\bigr).
\]
Comparing the coefficients of $z^n$ and using
\eqref{df:eq-positive-highest-coefficient} gives
\eqref{df:eq-right-positive} for $r+1$.
\end{proof}

Applying $\tau$, we obtain a surjective homomorphism
$\mathsf F^-=\tau\mathsf F^+\tau:
\mathscr Y^<\to\mathcal U^<$
satisfying \eqref{eq:Frobenius-roots} for the $f_r^{(n)}$. By \eqref{df:eq-Phi-tau} and
$\tau A_z\tau=A_z^{-1}$, we obtain
\[
 \mathsf F^-\Phi_{c,z}
 =\tau\mathsf F^+\Phi_{c,z}^{-1}\tau
 =\tau A_z^{-1}\mathsf F^+\tau
 =A_z\mathsf F^-.
\]
Thus we have, on both the positive and negative parts,
\begin{equation}\label{df:eq-half-equivariance}
 \mathsf F^\pm\Phi_{c,z}=A_z\mathsf F^\pm
 \qquad(c\in\mathbb F_p).
\end{equation}

\subsection{The Frobenius homomorphism on the Cartan part}
\label{df:subsec-cartan}

By Theorem~\ref{thm:input}, $\mathscr H$ is a polynomial
algebra in the $P_m$, $m\geq1$, over $\Bin_\kk(h_0)$.
We may therefore define an algebra homomorphism
$\vartheta:\mathscr H\to\mathcal T$ by
\begin{equation}\label{df:eq-cartan-definition}
 \vartheta|_{\Bin_\kk(h_0)}
 =\Fr_{\mathrm{fin}}|_{\Bin_\kk(h_0)},\qquad
 \vartheta(Q(u))=G(u)^{H_0}\Lambda(w^{-1}).
\end{equation}
\begin{lemma}\label{df:lem-B-image}
For every $c\in\mathbb Z$, we have
\begin{equation}\label{df:eq-cartan-quotient}
 \vartheta(B_{h_0+c}(u))=G(u)^{H_0}B_c(u),\qquad
 \vartheta\left(\frac{Q(u)}{B_{h_0+c}(u)}\right)
 =\frac{\Lambda(w^{-1})}{B_c(u)}.
\end{equation}
\end{lemma}

\begin{proof}
Iterating \eqref{eq:B-shift} over $\kk$, we obtain
\[
 B_{c+p}(u)
 =\prod_{j=0}^{p-1}\left(1+\frac{c+j}{u}\right)B_c(u)
 =G(u)B_c(u).
\]
It follows that
\begin{equation}\label{df:eq-B-period}
 B_{pn+c}(u)=G(u)^n B_c(u)\qquad(n,c\in\mathbb Z).
\end{equation}

For $N\geq0$, evaluation at $H_0=N$ is defined on
$\Bin_\kk(H_0)$ by sending $\binom{H_0}{b}$ to $\binom Nb$
modulo $p$. Since $\binom Nb=0$ for $b>N$ and $\binom NN=1$,
every element of $\Bin_\kk(H_0)$ is uniquely determined by
its evaluations at nonnegative integers.

By \eqref{pre:eq-finite-frobenius} and
\eqref{eq:Lucas-p-multiple}, we have
\[
 \left.\vartheta\left(\binom{h_0}{b}\right)\right|_{H_0=N}
 =
 \begin{cases}
  \binom N{b/p},&p\mid b,\\
  0,&p\nmid b,
 \end{cases}
 =\binom{pN}{b}.
\]
Hence, by linearity,
\[
 \left.\vartheta(f(h_0))\right|_{H_0=N}=f(pN)
 \qquad\text{for all }f\in\Bin_\kk(x).
\]
Applying this identity to each coefficient of $B_{h_0+c}(u)$
and using \eqref{df:eq-B-period}, we obtain
\[
 \left.\vartheta(B_{h_0+c}(u))\right|_{H_0=N}
 =B_{pN+c}(u)=G(u)^N B_c(u)
 =\left.G(u)^{H_0}B_c(u)\right|_{H_0=N}.
\]
Since the coefficients of both series belong to
$\Bin_\kk(H_0)$ and their evaluations agree for every
$N\geq0$, we obtain the first identity. The second follows
from \eqref{df:eq-cartan-definition}.
\end{proof}

\subsection{Comparison of the two basic identities}
\label{df:subsec-straightening}

By the triangular decomposition, there is a unique
linear map $\mathsf F:\mathscr Y\to\mathcal U$ such that
\begin{equation}\label{df:eq-full-linear}
 \mathsf F(x^-hx^+)
 =\mathsf F^-(x^-)\vartheta(h)\mathsf F^+(x^+)
\end{equation}
for $x^-\in\mathscr Y^<$, $h\in\mathscr H$
and $x^+\in\mathscr Y^>$. Since $\Phi_{c,z}$ and $A_z$ preserve the positive and negative
parts and fix the Cartan parts pointwise,
\eqref{df:eq-half-equivariance} gives
\begin{equation}\label{df:eq-full-equivariance}
 \mathsf F\Phi_{c,z}=A_z\mathsf F
 \qquad(c\in\mathbb F_p)
\end{equation}
as an equality of linear maps on $\mathscr Y[[z]]$. By \eqref{df:eq-Phi} and the definition of $S$, we have
\[
 \begin{aligned}
 \Phi_{0,u^{-1}}^{-1}(e_0)
 &=(1-u^{-1}S)^{-1}e_0
   =\sum_{r\geq0}e_ru^{-r}=E(u),\\
 \Phi_{0,u^{-1}}(f_1)
 &=(1-u^{-1}S)^{-1}f_1
   =\sum_{r\geq0}f_{r+1}u^{-r}=F(u).
 \end{aligned}
\]
Taking divided powers before specialization gives
\begin{equation}\label{df:eq-divided-currents}
 E(u)^{(n)}=\Phi_{0,u^{-1}}^{-1}(e_0^{(n)}),\qquad
 F(u)^{(n)}=\Phi_{0,u^{-1}}(f_1^{(n)}).
\end{equation}
It follows from \eqref{df:eq-half-equivariance} that
\[
 \mathsf F^+(E(u)^{(n)})=A_{u^{-1}}^{-1}(\mathsf F^+(e_0^{(n)})),
 \qquad
 \mathsf F^-(F(u)^{(n)})=A_{u^{-1}}(\mathsf F^-(f_1^{(n)})).
\]Both images vanish unless $p\mid n$. Since $w=u^pG(u)$, we have
\begin{equation}\label{df:eq-shift-factor}
 g(u^{-1})-u^{-p}S=G(u)(1-w^{-1}S).
\end{equation}
Thus \eqref{df:eq-current-automorphism} gives
\[
 \begin{aligned}
 A_{u^{-1}}^{-1}(E_0)
 &=G(u)^{-1}(1-w^{-1}S)^{-1}E_0
   =G(u)^{-1}E_{\rm cur}(w),\\
 A_{u^{-1}}(F_1)
 &=G(u)^{-1}(1-w^{-1}S)^{-1}F_1
   =G(u)^{-1}F_{\rm cur}(w).
 \end{aligned}
\]
Taking divided powers in these identities before
specialization and using \eqref{df:eq-half-equivariance}
and \eqref{df:eq-divided-currents}, we obtain
\begin{equation}\label{df:eq-current-images}
 \begin{aligned}
 \mathsf F^+(E(u)^{(pN)})
 &=A_{u^{-1}}^{-1}(E_0^{(N)})
   =G(u)^{-N}E_{\rm cur}(w)^{(N)},\\
 \mathsf F^-(F(u)^{(pN)})
 &=A_{u^{-1}}(F_1^{(N)})
   =G(u)^{-N}F_{\rm cur}(w)^{(N)}.
 \end{aligned}
\end{equation}

\begin{lemma}\label{df:lem-coefficient-extraction}
Let $T(v)=\sum_{j\geq0}T_jv^{-j}$ be a formal power series
with coefficients in a $\kk$-vector space. For $m\geq0$, we have
\begin{equation}\label{df:eq-current-coefficient}
 [u^{-m}]\frac{T(u^p-u)}{B_{1-m}(u)}
 =
 \begin{cases}
 T_{m/p},&p\mid m,\\
 0,&p\nmid m.
 \end{cases}
\end{equation}
\end{lemma}

\begin{proof}
Since $B_{-pj}(u)=G(u)^{-j}$ by \eqref{df:eq-B-period}, we have
\[
 T(u^p-u)=\sum_{j\geq0}T_j u^{-pj}G(u)^{-j}
          =\sum_{j\geq0}T_j u^{-pj}B_{-pj}(u).
\]
Hence
\[
 [u^{-m}]\frac{T(u^p-u)}{B_{1-m}(u)}
 =\sum_{pj\leq m}T_j
 [u^{-(m-pj)}]\frac{B_{-pj}(u)}{B_{1-m}(u)}.
\]
For $pj<m$, \eqref{eq:B-shift} gives
\[
 \frac{B_{-pj}(u)}{B_{1-m}(u)}
 =\prod_{k=pj+1}^{m-1}\left(1-\frac{k}{u}\right),
\]
which has degree at most $m-pj-1$ in $u^{-1}$. Thus only
the term with $pj=m$ contributes, and its coefficient is $1$.
\end{proof}

\begin{proposition}\label{df:prop-basic-compatibility}
For all $a,b\geq0$ and $s=0,1$, we have
\[
 \mathsf F(e_0^{(a)}f_s^{(b)})
 =\mathsf F^+(e_0^{(a)})\mathsf F^-(f_s^{(b)}).
\]
\end{proposition}

\begin{proof}
For $s=0$, the restriction of $\mathsf F$ to
$\mathcal U_\kk(\mathfrak{sl}_2)$ agrees with $\Fr_{\mathrm{fin}}$ on the
PBW basis $f_0^{(l)}\binom{h_0}m e_0^{(n)}$. The assertion
follows from the multiplicativity of $\Fr_{\mathrm{fin}}$.

Let $s=1$. Each summand in \eqref{eq:basic} is in triangular
order. Hence \eqref{df:eq-full-linear} gives its image as
\[
 (-1)^t[u^{-t}]\left(
 \mathsf F^-(F(u)^{(b-t)})
 \vartheta\left(\frac{Q(u)}{B_{h_0-a-b+t+1}(u)}\right)
 \mathsf F^+(E(u)^{(a-t)})\right).
\]
By \eqref{df:eq-divided-currents} and \eqref{df:eq-half-equivariance},
this expression vanishes unless $p\mid a-t$ and $p\mid b-t$.
Write $a-t=pA$ and $b-t=pB$. Since $1-a-b+t=1-t-p(A+B)$,
\eqref{df:eq-cartan-quotient} and \eqref{df:eq-B-period} give
\[
 \vartheta\left(\frac{Q(u)}{B_{h_0-a-b+t+1}(u)}\right)
 =\frac{\Lambda(w^{-1})}{B_{1-t-p(A+B)}(u)}
 =G(u)^{A+B}\frac{\Lambda(w^{-1})}{B_{1-t}(u)}.
\]
The factor $G(u)^{A+B}$ cancels the two powers of $G(u)$
in \eqref{df:eq-current-images}. Thus the image of the $t$th
summand is
\begin{equation}\label{df:eq-basic-summand}
 (-1)^t[u^{-t}]
 \frac{F_{\rm cur}(w)^{(B)}\Lambda(w^{-1})E_{\rm cur}(w)^{(A)}}
      {B_{1-t}(u)}.
\end{equation}
By Lemma~\ref{df:lem-coefficient-extraction}, this vanishes
unless $p\mid t$. Together with $p\mid a-t$ and $p\mid b-t$,
this implies that the whole sum vanishes if either $a$ or $b$
is not divisible by $p$.

Finally, let $a=pM$ and $b=pN$. For $t=pj$ we have $A=M-j$,
$B=N-j$ and $(-1)^t=(-1)^j$. Applying
\eqref{df:eq-current-coefficient} to \eqref{df:eq-basic-summand}
and summing over $j$, we obtain
\[
 \begin{aligned}
 \mathsf F(e_0^{(pM)}f_1^{(pN)})
 &=\sum_{j=0}^{\min(M,N)}(-1)^j[v^{-j}]
 \left(F_{\rm cur}(v)^{(N-j)}\Lambda(v^{-1})
       E_{\rm cur}(v)^{(M-j)}\right)\\
 &=E_0^{(M)}F_1^{(N)}
 \end{aligned}
\]
by Garland's identity \eqref{df:eq-current-basic}.
\end{proof}

\subsection{Multiplicativity}
\label{df:subsec-multiplicativity}

By \eqref{df:eq-full-linear}, $\mathsf F$ commutes with
left multiplication by elements of $\mathscr Y^<$ and
right multiplication by elements of $\mathscr Y^>$,
in the sense of \eqref{df:eq-triangular-stability} below. Since the divided powers $e_r^{(a)}$
and $f_s^{(b)}$ generate $\mathscr Y$, it remains to prove
\begin{equation}\label{df:eq-right-negative}
 \mathsf F(xf_s^{(b)})=\mathsf F(x)\mathsf F^-(f_s^{(b)})
 \qquad(x\in\mathscr Y,\ s,b\geq0).
\end{equation}
Proposition~\ref{df:prop-basic-compatibility} gives
\eqref{df:eq-right-negative} for $x=e_0^{(a)}$ and $s=0,1$.

We record the conjugation formulas for Garland's series
in arbitrary rank. In characteristic zero,
\eqref{eq:Garland-series} and the current relations
$[H_{i,m},X_{j,r}]=\pm a_{ij}X_{j,r+m}$ give
\begin{equation}\label{pre:eq-garland-conjugation}
 \begin{aligned}
 \Lambda_i(v)E_{j,r}\Lambda_i(v)^{-1}
 &=\exp\left(-a_{ij}\sum_{m\geq1}\frac{v^mS^m}{m}\right)E_{j,r}
 =(1-vS)^{a_{ij}}E_{j,r},\\
 \Lambda_i(v)F_{j,r}\Lambda_i(v)^{-1}
 &=(1-vS)^{-a_{ij}}F_{j,r}.
 \end{aligned}
\end{equation}
For fixed $j$, the $E_{j,r}$ commute with one another,
as do the $F_{j,r}$. By the multinomial formula, each
coefficient in the divided powers of the right-hand sides
of \eqref{pre:eq-garland-conjugation} is an integral linear
combination of products of divided powers. Thus the
conjugation formulas extend to all $E_{j,r}^{(n)}$ and
$F_{j,r}^{(n)}$ and remain valid after specialization to $\kk$.

\begin{lemma}\label{df:lem-Cartan-compatibility}
For $x\in\mathscr Y$, $y\in\mathscr Y^<$, $z\in\mathscr Y^>$
and $h\in\mathscr H$ we have
\begin{equation}\label{df:eq-triangular-stability}
 \begin{aligned}
 \mathsf F(yx)&=\mathsf F^-(y)\mathsf F(x),
 &\mathsf F(xz)&=\mathsf F(x)\mathsf F^+(z),\\
 \mathsf F(hx)&=\vartheta(h)\mathsf F(x),
 &\mathsf F(xh)&=\mathsf F(x)\vartheta(h).
 \end{aligned}
\end{equation}
\end{lemma}

\begin{proof}
The first two identities follow from \eqref{df:eq-full-linear}
and the multiplicativity of $\mathsf F^\pm$. Since $\mathsf F^-=\tau\mathsf F^+\tau$ and $\tau$ fixes
the Cartan parts pointwise, we have
$\mathsf F\tau=\tau\mathsf F$. Thus the fourth identity
follows from the third. For $x=x^-h'x^+$ in triangular order,
Theorem~\ref{thm:input}(1) gives $hx^-\in\mathscr Y^<\mathscr H$,
whence
\[
 \mathsf F(hx)=\mathsf F(hx^-)\vartheta(h')\mathsf F^+(x^+).
\]
It remains to prove that
$\mathsf F(hx^-)=\vartheta(h)\mathsf F^-(x^-)$.

For an invertible Cartan series $U$ whose conjugation preserves
the negative part, we have $Ux^-=(Ux^-U^{-1})U$ and hence
$\mathsf F(Ux^-)=\mathsf F^-(Ux^-U^{-1})\vartheta(U)$.
We shall prove
\begin{equation}\label{df:eq-conj-negative}
 \mathsf F^-(Ux^-U^{-1})
   =\vartheta(U)\mathsf F^-(x^-)\vartheta(U)^{-1}
\end{equation}
for $U=(1+v)^{h_0}$ and $U=Q(u)$.

Put $T(v)=(1+v)^{h_0}$ and take
$x^-=f_0^{(a_0)}\cdots f_M^{(a_M)}$, $n=\sum_r a_r$.
The relation $[h_0,f_r]=-2f_r$ gives the integral identity
$\binom{h_0}b x^-=x^-\binom{h_0-2n}b$. Summing over $b$ yields
\[
 T(v)x^-T(v)^{-1}=(1+v)^{-2n}x^-,
 \qquad
 \vartheta(T(v))=(1+v^p)^{H_0}.
\]
If $p\nmid a_r$ for some $r$, both sides of
\eqref{df:eq-conj-negative} vanish. Otherwise write $a_r=pA_r$
and $N=\sum_r A_r$. On the current side the same integral
identity gives
$\binom{H_0}b\mathsf F^-(x^-)=\mathsf F^-(x^-)\binom{H_0-2N}b$.
Using it with the variable $v^p$, we get
\[
 \begin{aligned}
 \mathsf F^-\bigl(T(v)x^-T(v)^{-1}\bigr)
   &=(1+v)^{-2pN}\mathsf F^-(x^-)
     =(1+v^p)^{-2N}\mathsf F^-(x^-)\\
   &=\vartheta(T(v))\mathsf F^-(x^-)\vartheta(T(v))^{-1}.
 \end{aligned}
\]
This proves \eqref{df:eq-conj-negative} for $T(v)$ by linearity.

By \cite[Lemma~3.1, (3.2)]{IF} we have
\begin{equation}\label{df:eq-Q-conjugation}
 Q(u)x^-Q(u)^{-1}=\Phi_{0,u^{-1}}\Phi_{1,u^{-1}}(x^-).
\end{equation}
Both sides preserve the negative integral form coefficientwise,
so the formula holds after specialization.  By \eqref{df:eq-cartan-definition},
\eqref{pre:eq-garland-conjugation} and the weight relation,
we have
\[
 \begin{aligned}
 \vartheta(Q(u))F_r^{(a)}\vartheta(Q(u))^{-1}
 &=G(u)^{-2a}
   \bigl((1-w^{-1}S)^{-2}F_r\bigr)^{(a)}\\
 &=\bigl((G(u)-u^{-p}S)^{-2}F_r\bigr)^{(a)}\\
 &=A_{u^{-1}}^2(F_r^{(a)}),
 \end{aligned}
\]
where the second equality follows from
\eqref{df:eq-shift-factor}. Since the $F_r^{(a)}$ generate
$\mathcal U^<$, conjugation by $\vartheta(Q(u))$ agrees
with $A_{u^{-1}}^2$ on $\mathcal U^<$. Applying \eqref{df:eq-half-equivariance} twice to
\eqref{df:eq-Q-conjugation} yields
\[
 \begin{aligned}
 \mathsf F^-(Q(u)x^-Q(u)^{-1})
 &=A_{u^{-1}}^2(\mathsf F^-(x^-))\\
 &=\vartheta(Q(u))\mathsf F^-(x^-)\vartheta(Q(u))^{-1}.
 \end{aligned}
\]
Since both conjugations preserve the negative part,
\eqref{df:eq-conj-negative} holds by iteration for any product
$U$ of the two series in independent variables. Thus
$\mathsf F(Ux^-)=\vartheta(U)\mathsf F^-(x^-)$. Taking a
coefficient in each variable gives the required equality for
every product of the $\binom{h_0}b$ and the $P_m$. 
\end{proof}

Following \cite[Section~3.3]{IF}, put $D_n(b)=[u^{-n}]F(u)^{(b)}$
for $n,b\geq0$. In particular, $D_0(b)=f_1^{(b)}$ and
$D_n(1)=f_{n+1}$.

\begin{lemma}\label{df:lem-negative-current}
For all $a,b,n\geq0$ we have
\[
 \mathsf F(e_0^{(a)}D_n(b))
 =\mathsf F^+(e_0^{(a)})\mathsf F^-(D_n(b)).
\]
\end{lemma}

\begin{proof}
We induct on $n$, simultaneously for all $a,b\geq0$.
For $n=0$ the assertion follows from $D_0(b)=f_1^{(b)}$
and Proposition~\ref{df:prop-basic-compatibility}. For $n>0$, \eqref{eq:basic} gives
\[
 e_0^{(n)}f_1^{(n+b)}
 =\sum_{t=0}^n(-1)^t[u^{-t}]
 \left(F(u)^{(n+b-t)}
       \frac{Q(u)}{B_{h_0-2n-b+t+1}(u)}
       E(u)^{(n-t)}\right).
\]
In the $t$th summand, only the coefficients $D_i(n+b-t)$
with $i\leq t$ occur. Thus $i=n$ is possible only when
$t=n$, hence
\begin{equation}\label{df:eq-paired-extraction}
 e_0^{(n)}f_1^{(n+b)}
 =(-1)^nD_n(b)+W,
 \qquad
 W\in
 \sum_{\substack{0\leq i<n\\c\geq0}}
 D_i(c)\mathscr H\mathscr Y^>.
\end{equation}
By induction and \eqref{df:eq-triangular-stability}, for
$i<n$, $h\in\mathscr H$
and $z\in\mathscr Y^>$ we have
\[
 \begin{aligned}
 \mathsf F(e_0^{(a)}D_i(c)hz)
 &=\mathsf F(e_0^{(a)}D_i(c))\vartheta(h)\mathsf F^+(z)\\
 &=\mathsf F^+(e_0^{(a)})\mathsf F(D_i(c)hz).
 \end{aligned}
\]
Thus $\mathsf F(e_0^{(a)}W)=\mathsf F^+(e_0^{(a)})\mathsf F(W)$.
On the other hand, Proposition~\ref{df:prop-basic-compatibility}
and the multiplicativity of $\mathsf F^+$ give
\[
 \begin{aligned}
 \mathsf F(e_0^{(a)}e_0^{(n)}f_1^{(n+b)})
 &=\binom{a+n}{a}\mathsf F^+(e_0^{(a+n)})
        \mathsf F^-(f_1^{(n+b)})\\
 &=\mathsf F^+(e_0^{(a)})\mathsf F(e_0^{(n)}f_1^{(n+b)}).
 \end{aligned}
\]
Substituting \eqref{df:eq-paired-extraction} on both sides
and cancelling the terms involving $W$ proves the desired assertion.
\end{proof}

Recall from \cite[Lemma~3.7]{IF} that, for $s,b\geq1$,
\begin{equation}\label{df:eq-negative-extraction}
 D_{(s-1)b}(b)=f_s^{(b)}
 +\sum_{1\leq j<s}\lambda_jf_j^{(b)}+V,
 \qquad \lambda_j\in\kk,
\end{equation}
where $V$ is a linear combination of negative PBW monomials
of total exponent $b$, each involving at least two divided
powers of positive order. In particular, all the divided
powers occurring in $V$ have order less than $b$.

\begin{proposition}\label{df:prop-full-homomorphism}
The map $\mathsf F:\mathscr Y\to\mathcal U$ is an algebra
homomorphism.
\end{proposition}

\begin{proof}
We prove \eqref{df:eq-right-negative} by induction on $b$,
simultaneously for all $x\in\mathscr Y$ and $s\geq0$. The case
$b=0$ is clear. Fix $b>0$ and assume that
\eqref{df:eq-right-negative} holds for all smaller orders.
For any product $v=f_{s_1}^{(b_1)}\cdots f_{s_l}^{(b_l)}$
with $b_j<b$ for every $j$, successive applications of the
induction hypothesis give
\begin{equation}\label{df:eq-smaller-orders}
 \mathsf F(xv)
 =\mathsf F(x)\mathsf F^-(f_{s_1}^{(b_1)})\cdots
   \mathsf F^-(f_{s_l}^{(b_l)})
 =\mathsf F(x)\mathsf F^-(v).
\end{equation}

\smallskip
\noindent\emph{Step 1. The case $x=e_0^{(a)}$.}
We induct on $s$. For $s=0,1$ the assertion is
Proposition~\ref{df:prop-basic-compatibility}. For $s\geq2$,
multiply \eqref{df:eq-negative-extraction} on the left by
$e_0^{(a)}$. By Lemma~\ref{df:lem-negative-current}, the
induction on $s$ and \eqref{df:eq-smaller-orders}, we obtain
\[
 \begin{aligned}
 \mathsf F(e_0^{(a)}f_s^{(b)})
 &=\mathsf F\left(e_0^{(a)}
   \left(D_{(s-1)b}(b)-\sum_{j=1}^{s-1}\lambda_jf_j^{(b)}-V\right)\right)\\
 &=\mathsf F^+(e_0^{(a)})\mathsf F^-\left(
 D_{(s-1)b}(b)-\sum_{j=1}^{s-1}\lambda_jf_j^{(b)}-V\right)\\
 &=\mathsf F^+(e_0^{(a)})\mathsf F^-(f_s^{(b)}).
 \end{aligned}
\]
This proves \eqref{df:eq-right-negative} for $x=e_0^{(a)}$
and all $s$. More generally,
\begin{equation}\label{df:eq-zero-index-mixed}
 \mathsf F(e_0^{(a)}v)=\mathsf F^+(e_0^{(a)})\mathsf F^-(v)
\end{equation}
for every negative PBW monomial $v$ of total exponent $b$.
For a single divided power this is the equality just proved,
and for a product of two or more nonconstant factors it follows
from \eqref{df:eq-smaller-orders}.

\smallskip
\noindent\emph{Step 2. The case $x=e_r^{(a)}$.}
We shall prove \eqref{df:eq-zero-index-mixed} with $e_0^{(a)}$
replaced by $e_r^{(a)}$ for every $v$ in the negative part
of weight $-b\alpha_1$. The case $r=0$ follows by linearity
from Step~1. Assume the assertion for $r$ and put
$\Phi=\Phi_{0,z}$. Since $\Phi^{-1}$ preserves the negative
part and the root lattice grading, each coefficient of
$\Phi^{-1}(v)$ has weight $-b\alpha_1$. Applying the induction
hypothesis on $r$ coefficientwise and using
\eqref{df:eq-full-equivariance} gives
\[
 \begin{aligned}
 \mathsf F\bigl(\Phi(e_r^{(a)})v\bigr)
 &=A_z\mathsf F\bigl(e_r^{(a)}\Phi^{-1}(v)\bigr)\\
 &=A_z\bigl(\mathsf F^+(e_r^{(a)})
              \mathsf F^-(\Phi^{-1}(v))\bigr)\\
 &=\mathsf F^+\bigl(\Phi(e_r^{(a)})\bigr)\mathsf F^-(v).
 \end{aligned}
\]
By \eqref{df:eq-positive-highest-coefficient}, comparison
of the coefficients of $z^a$ proves the assertion for $r+1$.
Taking $v=f_s^{(b)}$, we obtain
\begin{equation}\label{df:eq-mixed-generators}
 \mathsf F(e_r^{(a)}f_s^{(b)})
 =\mathsf F^+(e_r^{(a)})\mathsf F^-(f_s^{(b)})
 \qquad(a,r,s\geq0).
\end{equation}

\smallskip
\noindent\emph{Step 3. The case $x\in\mathscr Y^>$.}
Let $e=e_r^{(a)}$ with $a>0$ and $f=f_s^{(b)}$. For a word $z$
in the positive divided powers we have
$(ze)f=(zf)e+z[e,f]$.

In the triangular PBW expansion of $[e,f]$ the total negative
exponent of each monomial is at most $b-1$, cf.\
\cite[proof of Proposition~3.8]{IF}. In characteristic zero
\eqref{eq:drinfeld-ef} gives
\[
 [e_r,f_s^b]=\sum_{j=0}^{b-1}f_s^j h_{r+s}f_s^{b-1-j},
 \qquad
 [e_r^a,f_s^b]=\sum_{k=0}^{a-1}e_r^k[e_r,f_s^b]e_r^{a-1-k}.
\]
Moving the Cartan factors to the right in the first sum
preserves the total negative exponent $b-1$ by
Theorem~\ref{thm:input}(1) and homogeneity. The same argument
applies to $[e_r,v]$ for any product $v$ of negative generators,
since each summand replaces one $f_j$ by $h_{r+j}$.
Consequently, in
$e_rvhx^+=v(e_rh)x^++[e_r,v]hx^+$, the total negative exponent of each PBW monomial
on the right is at most the total negative exponent
of $v$. 
Applying this observation successively to the second sum
and dividing by $a!\,b!$ gives the bound for $[e,f]$.
Since $[e,f]$ belongs to the integral form, uniqueness of
the PBW expansion gives the same bound after specialization.

Write $[e,f]=\sum_\nu v_\nu h_\nu u_\nu$ in triangular
order. Each $v_\nu$ has total exponent less than $b$, so
\eqref{df:eq-smaller-orders} and \eqref{df:eq-triangular-stability}
give, for $z\in\mathscr Y^>$,
\[
 \begin{aligned}
 \mathsf F(z[e,f])
 &=\sum_\nu\mathsf F(zv_\nu)\vartheta(h_\nu)\mathsf F^+(u_\nu)\\
 &=\mathsf F^+(z)\mathsf F([e,f])
 =\mathsf F^+(z)[\mathsf F^+(e),\mathsf F^-(f)].
 \end{aligned}
\]
In the last equality we used \eqref{df:eq-mixed-generators}
for $ef$ and \eqref{df:eq-full-linear} for $fe$.

We now induct on the length of the positive word. The assertion
is clear for the empty word. Assuming it for $z$, we have
\[
 \begin{aligned}
 \mathsf F((ze)f)
 &=\mathsf F(zf)\mathsf F^+(e)+\mathsf F(z[e,f])\\
 &=\mathsf F^+(z)\bigl(\mathsf F^-(f)\mathsf F^+(e)
     +[\mathsf F^+(e),\mathsf F^-(f)]\bigr)\\
 &=\mathsf F^+(ze)\mathsf F^-(f).
 \end{aligned}
\]
This proves \eqref{df:eq-right-negative} for all $x\in\mathscr Y^>$.

\smallskip
\noindent\emph{Step 4. The general case.}
By the triangular decomposition it suffices to take $x=yhz$,
where $y\in\mathscr Y^<$, $h\in\mathscr H$ and $z\in\mathscr Y^>$.
By \eqref{df:eq-triangular-stability} and Step~3,
\[
 \begin{aligned}
 \mathsf F(yhzf)
 &=\mathsf F^-(y)\vartheta(h)\mathsf F(zf)\\
 &=\mathsf F^-(y)\vartheta(h)\mathsf F^+(z)\mathsf F^-(f)
 =\mathsf F(yhz)\mathsf F^-(f).
 \end{aligned}
\]
This completes the induction on $b$. Since the $e_r^{(a)}$
and $f_s^{(b)}$ generate $\mathscr Y$, the assertion follows
from \eqref{df:eq-triangular-stability} and \eqref{df:eq-right-negative}.
\end{proof}

\subsection{The kernel}
\label{df:subsec-kernel}

Set $\Fr_Y=\mathsf F$. By Proposition~\ref{df:prop-full-homomorphism},
$\Fr_Y$ is an algebra homomorphism satisfying
\eqref{eq:Frobenius-roots}--\eqref{eq:Frobenius-Q}. The
values on the root divided powers determine it uniquely.
Since $\Fr_Y$ kills $e_r,f_r$ and $h_r=[e_r,f_0]$ for
$r\geq0$, we have $J\subseteq\ker\Fr_Y$.

\begin{proposition}\label{prop:rank-one-Frobenius-kernel}
The homomorphism $\Fr_Y$ induces an isomorphism
\[
 \mathscr Y/J\xrightarrow{\sim}\mathcal U
\]
under which $\pi(\mathscr H)$ corresponds to $\mathcal T$.
\end{proposition}

\begin{proof}
For $x=e_r,f_r$ and $m\geq1$, we have
\[
 mx^{(m)}=xx^{(m-1)},\qquad
 m\binom{h_0}m=h_0\binom{h_0-1}{m-1}.
\]
Thus $x^{(m)}$ and $\binom{h_0}m$ belong to $J$ if $p\nmid m$. For the $P_m$, write \eqref{eq:Q-difference} in the form
\[
 \sum_{j\geq0}P_ju^{-j}(1+u^{-1})^{h_0-j}
 =\left(1+\sum_{r\geq0}h_ru^{-r-1}\right)Q(u).
\]
Comparing coefficients of $u^{-m-1}$ and cancelling
$P_{m+1}$ and $h_0P_m$ gives
\begin{equation}\label{df:eq-P-recurrence}
 mP_m=\sum_{j=0}^{m-1}
 \left(\binom{h_0-j}{m+1-j}-h_{m-j}\right)P_j
 \qquad(m\geq1).
\end{equation}
Since $h_r\in J$ for all $r\geq0$, we obtain
\[
 m\pi(P_m)=\sum_{j=0}^{m-1}
 \pi\left(\binom{h_0-j}{m+1-j}\right)\pi(P_j).
\]
For $p\nmid m$ this expresses $\pi(P_m)$ in terms of the
$\pi(P_j)$ with $j<m$ over $\pi(\Bin_\kk(h_0))$. Induction
on $m$, starting with $P_0=1$, shows that $\pi(\mathscr H)$
is generated over $\pi(\Bin_\kk(h_0))$ by the $\pi(P_{pn})$,
$n\geq1$. By \eqref{pre:eq-yangian-pbw}, the classes of
\begin{equation}\label{df:eq-quotient-spanning-products}
 \left(\prod_r^{\longleftarrow} f_r^{(pa_r)}\right)
 \binom{h_0}{pb}
 \left(\prod_{n\geq1}P_{pn}^{c_n}\right)
 \left(\prod_r^{\longrightarrow} e_r^{(pd_r)}\right)
\end{equation}
therefore span $\mathscr Y/J$, with the root factors ordered
as in \eqref{df:eq-pbw-orders}. On the other hand, \eqref{eq:Frobenius-Q} gives
\[
 \sum_{m\geq0}\Fr_Y(P_m)u^{-m}
 =G(u)^{H_0}\Lambda(w^{-1})
 =\sum_{j\geq0}\Lambda_j u^{-pj}G(u)^{H_0-j}.
\]
Taking the coefficient of $u^{-pn}$, we obtain
\begin{equation}\label{df:eq-cartan-leading}
 \Fr_Y(P_{pn})=\Lambda_n+
 \sum_{j=0}^{n-1}\bigl([u^{-p(n-j)}]G(u)^{H_0-j}\bigr)\Lambda_j.
\end{equation}
The coefficients in the sum belong to $\Bin_\kk(H_0)$ by
Vandermonde's identity. Thus \eqref{df:eq-cartan-leading} is
a unitriangular change of polynomial generators over
$\Bin_\kk(H_0)$, and the products
$\binom{H_0}b\prod_{n\geq1}\Fr_Y(P_{pn})^{c_n}$ form a
$\kk$-basis of $\mathcal T$. By \eqref{eq:Frobenius-roots},
\eqref{eq:Frobenius-binomial} and the triangular decomposition
of $\mathcal U$, the images of
\eqref{df:eq-quotient-spanning-products} form a basis of
$\mathcal U$. The induced map is therefore an isomorphism.
Taking all $a_r=d_r=0$ in \eqref{df:eq-quotient-spanning-products}  gives the assertion on $\pi(\mathscr H)$.
\end{proof}

This completes the proof of Theorem~\ref{thm:rank-one-Frobenius}.

\section{The Frobenius homomorphism in classical type}
\label{sec:classical-Frobenius}

Let $\mathfrak g$ be of classical type. We use the notation
$J,\mathcal C_\kk(\mathfrak g)$ and $\pi$ of \eqref{eq:quotient}
and retain $G(u)=1-u^{-(p-1)}$ and $w=u^p-u=u^pG(u)$
from \eqref{df:eq-Gw}.

\begin{theorem}\label{thm:classical-Frobenius}
There exists a unique $\kk$-algebra homomorphism
$\Fr_Y:\mathscr Y_\kk(\mathfrak g)\to\mathcal U_\kk(\mathfrak g[t])$
such that, for $(x,X)=(e,E)$ or $(f,F)$,
\begin{equation}\label{eq:general-Fr-roots}
 \Fr_Y(x_{i,r}^{(a)})
 =
 \begin{cases}
 X_{i,r}^{(a/p)},&p\mid a,\\
 0,&p\nmid a,
 \end{cases}
 \qquad i\in I,\quad r,a\geq0.
\end{equation}
On the Cartan part, we have
\begin{align}
 \Fr_Y\left(\binom{h_{i,0}}a\right)
 &=
 \begin{cases}
 \binom{H_{i,0}}{a/p},&p\mid a,\\
 0,&p\nmid a,
 \end{cases}
 \label{eq:general-Fr-binomial}\\
 \Fr_Y(Q_i(u))
 &=G(u)^{H_{i,0}}\Lambda_i(w^{-1}).
 \label{eq:general-Fr-Q}
\end{align}
The homomorphism is surjective with kernel $J$ and induces an
isomorphism $\mathcal C_\kk(\mathfrak g)\simeq
\mathcal U_\kk(\mathfrak g[t])$.
\end{theorem}

We first extend the rank-one homomorphisms to the positive
part of $\mathscr Y_\kk(\mathfrak g)$ by induction on
the height of the weight. For this we need the commutation
relations between the Cartan generators corresponding to
$\alpha_i$ and the positive divided powers corresponding
to $\alpha_j$, $i\ne j$.

\subsection{Rank-one homomorphisms and Cartan commutation}
\label{lf:subsec-nodes}

Fix $i\in I$. Recall the rank-one embedding \cite[(4.1)]{IF}
\begin{equation}\label{eq:rank-one-embedding}
 \iota_i:Y(\mathfrak{sl}_2)\longrightarrow Y(\mathfrak g),
 \qquad x_r\longmapsto d_i^{-r}x_{i,r}\quad(x=e,f,h).
\end{equation}
Since $d_i\in R^\times$, the image of
$\mathcal Y_R(\mathfrak{sl}_2)$ under $\iota_i$ is the
$R$-subalgebra of $\mathcal Y_R(\mathfrak g)$ generated
by the $e_{i,r}^{(a)}$ and $f_{i,r}^{(a)}$. By \eqref{eq:Q-difference} and
uniqueness in characteristic zero,
\[
 \iota_i(H(u))=H_i(d_i u),\qquad
 \iota_i(Q(u))=Q_i(d_i u),\qquad
 \iota_i(P_m)=d_i^{-m}P_{i,m}.
\]
Thus $\iota_i$ maps distinct PBW monomials to unit multiples
of distinct monomials in \eqref{pre:eq-yangian-pbw}.
In particular, it remains injective after specialization. We denote its image by
\[
 \mathscr Y_{\kk,i}=\iota_i(\mathscr Y_\kk(\mathfrak{sl}_2))
 =\kk\langle e_{i,r}^{(n)},f_{i,r}^{(n)}
      \mid r\geq0,\ n\geq1\rangle.
\]

Similarly, the embedding
$\mathfrak{sl}_2[t]\to\mathfrak g[t]$ corresponding to
$\alpha_i$, composed with the change of variable
$t\mapsto d_i^{-1}t$, sends $X_r$ to $d_i^{-r}X_{i,r}$
for $X=E,F,H$. This map preserves
the integral forms and induces an embedding
\[
 \iota_i^{\mathrm{cur}}:
 \mathcal U_\kk(\mathfrak{sl}_2[t])
 \longrightarrow\mathcal U_\kk(\mathfrak g[t]),\qquad
 X_r^{(a)}\longmapsto d_i^{-ra}X_{i,r}^{(a)}
 \quad(X=E,F).
\]
On the Cartan part this embedding satisfies
\[
 \iota_i^{\mathrm{cur}}\left(\binom{H_0}a\right)
     =\binom{H_{i,0}}a,\qquad
 \iota_i^{\mathrm{cur}}(\Lambda(v))=\Lambda_i(v/d_i).
\]

By Theorem~\ref{thm:rank-one-Frobenius}, we obtain an algebra
homomorphism
$\Fr_i:\mathscr Y_{\kk,i}\to\mathcal U_\kk(\mathfrak g[t])$
determined by
\[
 \Fr_i(\iota_i(a))
 =\iota_i^{\mathrm{cur}}(\Fr_Y(a)),
 \qquad a\in\mathscr Y_\kk(\mathfrak{sl}_2),
\]
where $\Fr_Y$ on the right denotes the rank-one Frobenius
homomorphism. For $(x,X)=(e,E)$ or $(f,F)$, we have
\[
 \begin{aligned}
 d_i^{-rpN}\Fr_i(x_{i,r}^{(pN)})
 &=\Fr_i\bigl(\iota_i(x_r^{(pN)})\bigr)\\
 &=\iota_i^{\mathrm{cur}}(X_r^{(N)})
 =d_i^{-rN}X_{i,r}^{(N)}.
 \end{aligned}
\]
Since $d_i\in\mathbb F_p^\times$, the two scalar factors
coincide. For $p\nmid a$ the same calculation gives
$\Fr_i(x_{i,r}^{(a)})=0$. Thus $\Fr_i$ satisfies
\eqref{eq:general-Fr-roots} at node $i$.

The formula for the binomial elements follows from
$\iota_i(h_0)=h_{i,0}$ and $\iota_i^{\mathrm{cur}}(H_0)=H_{i,0}$.
For the Cartan series we use $\iota_i(Q(u))=Q_i(d_i u)$ and
\eqref{eq:Frobenius-Q} to obtain
\[
 \begin{aligned}
 \Fr_i(Q_i(d_i u))
 &=\iota_i^{\mathrm{cur}}\bigl(G(u)^{H_0}\Lambda(w^{-1})\bigr)
   =G(u)^{H_{i,0}}\Lambda_i((d_iw)^{-1})\\
 &=G(d_i u)^{H_{i,0}}\Lambda_i\bigl(((d_i u)^p-d_i u)^{-1}\bigr),
 \end{aligned}
\]
since $G(d_i u)=G(u)$ and $(d_i u)^p-d_i u=d_iw$. Replacing
$u$ by $u/d_i$ gives \eqref{eq:general-Fr-Q} at $i$.

Let $\mathscr H_{\kk,i}$ denote the Cartan part of
$\mathscr Y_{\kk,i}$. By the PBW theorem, multiplication
identifies $\mathscr H_\kk$ with the tensor product of
the $\mathscr H_{\kk,i}$, $i\in I$. Since the images of
these subalgebras under the $\Fr_i$ lie in the commutative
algebra $\mathcal U_\kk^0(\mathfrak g[t])$, their restrictions
define an algebra homomorphism
$\vartheta:\mathscr H_\kk\to\mathcal U_\kk^0(\mathfrak g[t])$
given by
\begin{equation}\label{lf:eq-cartan-map}
 \vartheta\Bigl(\prod_{i\in I}h_i\Bigr)
 =\prod_{i\in I}\Fr_i(h_i),
 \qquad h_i\in\mathscr H_{\kk,i}.
\end{equation}

For $i\ne j$, it follows from \eqref{eq:drinfeld-ef} that
$e_{j,r}^{(a)}$ and $f_{i,s}^{(b)}$ commute, as do their
images under $\Fr_j$ and $\Fr_i$, respectively.

\begin{lemma}\label{classical:cartan-exchanges}
Let $i,j\in I$ with $i\ne j$, and let $C$ be either
$(1+v)^{h_{i,0}}$ or $Q_i(u)$. If $x$ belongs to the
positive part of $\mathscr Y_{\kk,j}$, then so does each
coefficient of $C^{-1}xC$, and
\begin{equation}\label{lf:eq-node-conjugation}
 \Fr_j(C^{-1}xC)
 =\vartheta(C)^{-1}\Fr_j(x)\vartheta(C).
\end{equation}
\end{lemma}

\begin{proof}
Since $\Fr_j$ is an algebra homomorphism, it suffices to
consider $x=e_{j,r}^{(a)}$. For $C=(1+v)^{h_{i,0}}$, applying \eqref{eq:drinfeld-weight}
before specialization and using \eqref{eq:general-Fr-binomial}
at $i$ gives
\[
 C^{-1}e_{j,r}^{(a)}C=(1+v)^{-aa_{ij}}e_{j,r}^{(a)},
 \qquad \vartheta(C)=(1+v^p)^{H_{i,0}}.
\]
Both sides of \eqref{lf:eq-node-conjugation} vanish if $p\nmid a$.
For $a=pN$ the corresponding weight relation in the current
hyperalgebra gives
\[
 \Fr_j(C^{-1}e_{j,r}^{(pN)}C)
 =(1+v^p)^{-Na_{ij}}E_{j,r}^{(N)}
 =\vartheta(C)^{-1}E_{j,r}^{(N)}\vartheta(C).
\]

We next consider $C=Q_i(u)$. Put $z=u^{-1}$ and
$k=-a_{ij}$, and let $S$ denote the shift of the current
index. Taking the inverse of the conjugation in
\cite[Lemma~4.2, (4.7)--(4.8)]{IF}, we obtain
\begin{equation}\label{lf:eq-Q-conjugation}
 Q_i(u)^{-1}e_{j,r}Q_i(u)
 =\prod_{\ell=0}^{k-1}
   \bigl(1-z(S+c_\ell)\bigr)e_{j,r},
 \qquad c_\ell=d_i(k/2-\ell),
\end{equation}
where the product is understood to be $1$ if $k=0$. For $c\in R$, the rank-one automorphism \eqref{df:eq-Phi}
satisfies
\[
 \begin{aligned}
 \iota_j\Phi_{c/d_j,d_jz}(e_r)
 &=\iota_j\bigl((1-cz)e_r-d_jze_{r+1}\bigr)\\
 &=d_j^{-r}\bigl(1-z(S+c)\bigr)e_{j,r}.
 \end{aligned}
\]
Taking divided powers in characteristic zero and using
the integrality of the automorphisms $\Phi_{c/d_j,d_jz}$,
we obtain, for $b$ in the positive part of
$\mathscr Y_\kk(\mathfrak{sl}_2)$,
\begin{equation}\label{lf:eq-Q-Phi}
 Q_i(u)^{-1}\iota_j(b)Q_i(u)
 =\iota_j\left(
   \left(\prod_{\ell=0}^{k-1}
   \Phi_{c_\ell/d_j,d_jz}\right)(b)\right).
\end{equation}
In particular, all coefficients on the left belong to
the positive part at $j$.

Since $c_\ell/d_j\in\mathbb F_p$ after specialization,
\eqref{df:eq-half-equivariance} gives the same automorphism
$A_{d_jz}$ for each of the $k$ factors in \eqref{lf:eq-Q-Phi}.
Thus
\[
 \Fr_j\bigl(Q_i(u)^{-1}\iota_j(b)Q_i(u)\bigr)
 =\iota_j^{\mathrm{cur}}
   \bigl(A_{d_jz}^k(\mathsf F^+(b))\bigr).
\]
Under the embedding $\iota_j^{\mathrm{cur}}$, the action
of $A_{d_jz}$ is given by
\[
 \begin{aligned}
 \iota_j^{\mathrm{cur}}A_{d_jz}(E_r)
 &=d_j^{-r}\bigl(1-(d_jz)^{p-1}
       -(d_jz)^pd_j^{-1}S\bigr)E_{j,r}\\
 &=d_j^{-r}\bigl(G(u)-u^{-p}S\bigr)E_{j,r},
 \end{aligned}
\]
where we have used $d_j^{p-1}=1$. Taking $b=e_r^{(a)}$
and using \eqref{df:eq-Aplus} together with
$d_j^{-rpN}=d_j^{-rN}$ gives
\begin{equation}\label{lf:eq-Q-on-divided}
 \Fr_j\bigl(Q_i(u)^{-1}e_{j,r}^{(a)}Q_i(u)\bigr)
 =
 \begin{cases}
 \bigl((G(u)-u^{-p}S)^k E_{j,r}\bigr)^{(N)},
       &a=pN,\\
 0,&p\nmid a.
 \end{cases}
\end{equation}
The divided power on the right is given by the multinomial
formula for the commuting currents
$E_{j,r},\ldots,E_{j,r+k}$. On the other hand, $\vartheta(Q_i(u))=
G(u)^{H_{i,0}}\Lambda_i(w^{-1})$. By
\eqref{pre:eq-garland-conjugation} and the weight relation,
\[
 \begin{aligned}
 \vartheta(Q_i(u))^{-1}E_{j,r}\vartheta(Q_i(u))
 &=G(u)^k(1-w^{-1}S)^kE_{j,r}\\
 &=\bigl(G(u)-u^{-p}S\bigr)^kE_{j,r},
 \end{aligned}
\]
since $w=u^pG(u)$. Taking divided powers before specialization
and comparing with \eqref{lf:eq-Q-on-divided} proves
\eqref{lf:eq-node-conjugation}.
\end{proof}

\begin{corollary}\label{lf:cor-node-exchange}
Let $i,j\in I$. For $h\in\mathscr H_{\kk,i}$ and $x$
in the positive part of $\mathscr Y_{\kk,j}$, there exist
elements $h_\nu\in\mathscr H_{\kk,i}$ and positive PBW
monomials $x_\nu$ at $j$ such that
\begin{equation}\label{lf:eq-node-exchange}
 xh=\sum_\nu h_\nu x_\nu,\qquad
 \Fr_j(x)\vartheta(h)
 =\sum_\nu\vartheta(h_\nu)\Fr_j(x_\nu).
\end{equation}
If $x$ is homogeneous, the $x_\nu$ may all be taken
to have weight $\operatorname{wt}x$.
\end{corollary}

\begin{proof}
For $i=j$, the rank-one PBW expansion of $xh$ has no negative
factors by Theorem~\ref{thm:input}(1). Applying $\Fr_i$ gives
the second equality. Suppose that $i\ne j$ and let $C(t)$ be either
$(1+t)^{h_{i,0}}$ or $Q_i(t^{-1})$. Write
\[
 C(t)=\sum_{m\geq0}C_mt^m,\qquad
 C(t)^{-1}xC(t)=\sum_{s\geq0}x_st^s.
\]
By Lemma~\ref{classical:cartan-exchanges}, each $x_s$ belongs
to the positive part at $j$. Comparing coefficients of $t^m$
in $xC(t)=C(t)(C(t)^{-1}xC(t))$ and using
\eqref{lf:eq-node-conjugation}, we obtain
\[
 xC_m=\sum_{s=0}^m C_{m-s}x_s,\qquad
 \Fr_j(x)\vartheta(C_m)
 =\sum_{s=0}^m\vartheta(C_{m-s})\Fr_j(x_s).
\]
The $C_m$ for the two choices of $C(t)$ generate
$\mathscr H_{\kk,i}$. Applying these identities successively
and expanding the positive factors in the rank-one PBW basis
gives \eqref{lf:eq-node-exchange}. The assertion on weights
follows from the root lattice grading.
\end{proof}

\subsection{The positive and negative parts}
\label{lf:subsec-positive}

For a word
$W=x_1\cdots x_m$ in the positive simple-root divided powers,
where $x_j=e_{i_j,r_j}^{(a_j)}$ with $a_j>0$, put
\begin{equation}\label{lf:eq-word-image}
 W^{\Fr}=\Fr_{i_1}(x_1)\cdots\Fr_{i_m}(x_m),\qquad
 \operatorname{wt}W=\sum_{j=1}^m a_j\alpha_{i_j}.
\end{equation}
For the empty word, put $1^{\Fr}=1$. Clearly,
$(VW)^{\Fr}=V^{\Fr}W^{\Fr}$. Since the words $W$ span
$\mathscr Y_\kk^>(\mathfrak g)$, it suffices to show
that the assignment $W\mapsto W^{\Fr}$ respects all
linear relations among them, i.e.,
\begin{equation}\label{lf:eq-relations}
 \sum_\mu b_\mu W_\mu=0
 \quad\Longrightarrow\quad
 \sum_\mu b_\mu W_\mu^{\Fr}=0,
 \qquad b_\mu\in\kk.
\end{equation}

For $\lambda=\sum_i n_i\alpha_i\in Q^+$ write
$\operatorname{ht}\lambda=\sum_i n_i$. By the root lattice grading, we may assume that all the
$W_\mu$ have the same weight $\lambda$.

\begin{lemma}\label{lf:lem-current-commutators}
Let $c\in\mathcal U_\kk^>(\mathfrak g[t])$. For each $i\in I$,
the sum of the terms in the triangular PBW expansion of
$cF_{i,0}$ containing no negative factor is $[c,F_{i,0}]$.
Moreover, if $[c,F_{i,0}]=0$ for all $i\in I$, then
$c\in\kk1$.
\end{lemma}

\begin{proof}
Let $\beta\in\Delta^+$ and let $M$ be a positive PBW monomial
all of whose root factors have height at least
$\operatorname{ht}\beta$. We first determine the terms of
$[M,F_{\beta,0}]$ containing a Cartan factor.

We first work in characteristic zero. If $\gamma\ne\beta$
is a root occurring in $M$, then $\gamma-\beta$, whenever
it is a root, is positive since
$\operatorname{ht}\gamma\geq\operatorname{ht}\beta$.
Thus only the factors $E_{\beta,r}^{(a)}$ can contribute
Cartan terms to $[M,F_{\beta,0}]$. Put $H_{\beta,r}=H_\beta\otimes t^r$. Since
\[
 [E_{\beta,r},F_{\beta,0}]=H_{\beta,r},\qquad
 [H_{\beta,r},E_{\beta,r}]=2E_{\beta,2r},
\]
we have, for $a\geq2$,
\[
 \begin{aligned}
 [E_{\beta,r}^a,F_{\beta,0}]
 &=\sum_{j=0}^{a-1}
      E_{\beta,r}^jH_{\beta,r}E_{\beta,r}^{a-1-j}=aH_{\beta,r}E_{\beta,r}^{a-1}
   -a(a-1)E_{\beta,2r}E_{\beta,r}^{a-2}.
 \end{aligned}
\]
Dividing by $a!$, we obtain
\begin{equation}\label{lf:eq-root-commutator}
 [E_{\beta,r}^{(a)},F_{\beta,0}]
 =H_{\beta,r}E_{\beta,r}^{(a-1)}
   -E_{\beta,2r}E_{\beta,r}^{(a-2)}.
\end{equation}
The same formula holds for $a=1$ with the second term
omitted. Since both sides belong to the integral form,
\eqref{lf:eq-root-commutator} remains valid after
specialization.

Write $a_{\beta,r}$ for the exponent of the factor at
$(\beta,r)$ in $M$. If $a_{\beta,r}>0$, denote by
$M_{\beta,r}$ the PBW monomial obtained from $M$ by
decreasing this exponent by one. Moving each $H_{\beta,r}$
in \eqref{lf:eq-root-commutator} to the left introduces
only positive root vectors. Hence the product rule gives
\begin{equation}\label{lf:eq-remove-root}
 [M,F_{\beta,0}]
 \equiv
 \sum_{r:\,a_{\beta,r}>0}H_{\beta,r}M_{\beta,r}
 \pmod{\mathcal U_\kk^>(\mathfrak g[t])}.
\end{equation}
Here the calculation may first be made in characteristic
zero. Both the commutator and the sum on the right belong
to the integral form, so their difference belongs to its
positive part by the triangular PBW theorem. This gives
\eqref{lf:eq-remove-root} after specialization.

For $\beta=\alpha_i$ the condition on the root factors of
$M$ is automatic. Thus, for every
$c\in\mathcal U_\kk^>(\mathfrak g[t])$, we have
\begin{equation}\label{lf:eq-current-bracket}
 cF_{i,0}=F_{i,0}c+[c,F_{i,0}],\qquad
 [c,F_{i,0}]\in
 \mathcal U_\kk^0(\mathfrak g[t])\,
 \mathcal U_\kk^>(\mathfrak g[t]).
\end{equation}
The first assertion follows from the triangular decomposition.

Suppose now that $[c,F_{i,0}]=0$ for all $i\in I$.
Since the $F_{i,0}$ generate all the $F_{\beta,0}$ by
Lie brackets, we have $[c,F_{\beta,0}]=0$ for every
$\beta\in\Delta^+$. Write $c=\sum_M c_M M$ in the positive PBW basis and
suppose that $c\notin\kk1$. Choose a root $\beta$ of
minimal height among those occurring in the monomials
$M$ with $c_M\ne0$. Applying \eqref{lf:eq-remove-root}
to each such monomial, we obtain
\[
 0=[c,F_{\beta,0}]
 \equiv\sum_{r\geq0}H_{\beta,r}
       \sum_{M:\,a_{\beta,r}>0}c_M M_{\beta,r}
 \pmod{\mathcal U_\kk^>(\mathfrak g[t])}.
\]
Since $1,H_{\beta,r}$, $r\geq0$, are linearly independent
in the Cartan part, the triangular decomposition gives
\[
 \sum_{M:\,a_{\beta,r}>0}c_M M_{\beta,r}=0
 \qquad\text{for each }r\geq0.
\]
For fixed $r$, distinct PBW monomials $M$ with
$a_{\beta,r}>0$ give rise to distinct PBW monomials
$M_{\beta,r}$. Hence $c_M=0$ whenever $a_{\beta,r}>0$
for some $r\geq0$, contradicting the choice of $\beta$.
Thus $c\in\kk1$.
\end{proof}

By Lemma~\ref{lf:lem-current-commutators}, to prove
\eqref{lf:eq-relations} for $\lambda\ne0$, it suffices
to show that $\sum_\mu b_\mu W_\mu^{\Fr}$ commutes with
every $F_{i,0}$. Since $\Fr_i(f_{i,0}^{(p)})=F_{i,0}$,
we compare the triangular expansions of $Wf_{i,0}^{(p)}$
and $W^{\Fr}F_{i,0}$. More generally, we have the
following lemma.

\begin{lemma}\label{lf:lem-common-expansion}
Let $W$ be a word as in \eqref{lf:eq-word-image}. For
$i\in I$ and $s,n\geq0$, we have expansions
\begin{equation}\label{lf:eq-word-exchange}
 \begin{aligned}
 Wf_{i,s}^{(n)}
   &=\sum_\nu y_\nu h_\nu W_\nu,\\
 W^{\Fr}\Fr_i(f_{i,s}^{(n)})
   &=\sum_\nu\Fr_i(y_\nu)\vartheta(h_\nu)W_\nu^{\Fr},
 \end{aligned}
\end{equation}
where $y_\nu$ is a negative PBW monomial at $i$,
$h_\nu\in\mathscr H_{\kk,i}$ and $W_\nu$ is a word in the
positive simple-root divided powers. The factors in $W_\nu$
need not be in PBW order. For each summand we have
\[
 \operatorname{wt}y_\nu+\operatorname{wt}W_\nu
 =\operatorname{wt}W-n\alpha_i.
\]
\end{lemma}

\begin{proof}
We argue by induction on the length of $W$. For the empty
word take $y_1=f_{i,s}^{(n)}$ and $h_1=W_1=1$. Write $W=xV$, where $x=e_{j,r}^{(a)}$. Applying the
induction hypothesis to $V$ and multiplying on the left
by $x$ and $\Fr_j(x)$, respectively, we obtain
\[
 \begin{aligned}
 Wf_{i,s}^{(n)}
   &=\sum_\nu(xy_\nu h_\nu)V_\nu,\\
 W^{\Fr}\Fr_i(f_{i,s}^{(n)})
   &=\sum_\nu
     \bigl(\Fr_j(x)\Fr_i(y_\nu)\vartheta(h_\nu)\bigr)
     V_\nu^{\Fr}.
 \end{aligned}
\]

Fix $\nu$ and write $y=y_\nu$, $h=h_\nu$. If $j=i$,
take the triangular PBW expansion of $xyh$ in
$\mathscr Y_{\kk,i}$ and apply the homomorphism $\Fr_i$.
This gives
\[
 \begin{aligned}
 xyh&=\sum_\mu y'_\mu h'_\mu x'_\mu,\\
 \Fr_i(x)\Fr_i(y)\vartheta(h)
   &=\sum_\mu
     \Fr_i(y'_\mu)\vartheta(h'_\mu)\Fr_i(x'_\mu),
 \end{aligned}
\]
where $y'_\mu$ and $x'_\mu$ are negative and positive PBW
monomials at $i$, respectively, and the scalar coefficients
are included in $h'_\mu$. If $j\ne i$, then $x$ commutes with $y$ by
\eqref{eq:drinfeld-ef}, and $\Fr_j(x)$ commutes with
$\Fr_i(y)$. Thus \eqref{lf:eq-node-exchange} gives
\[
 \begin{aligned}
 xyh&=y(xh)=\sum_\mu yh'_\mu x'_\mu,\\
 \Fr_j(x)\Fr_i(y)\vartheta(h)
   &=\Fr_i(y)\Fr_j(x)\vartheta(h)
     =\sum_\mu\Fr_i(y)\vartheta(h'_\mu)\Fr_j(x'_\mu),
 \end{aligned}
\]
where now the $x'_\mu$ are positive PBW monomials at $j$.

In either case $x'_\mu V_\nu$ is a word in the positive simple-root
divided powers. By \eqref{lf:eq-word-image} and the multiplicativity
of $\Fr_j$, its image as a word is
$(x'_\mu V_\nu)^{\Fr}=\Fr_j(x'_\mu)V_\nu^{\Fr}$.
Substituting these expansions gives \eqref{lf:eq-word-exchange}.
All the exchanges preserve the root lattice grading, which gives
the assertion on weights.
\end{proof}

With $c\in\mathscr H_{\kk,i}$ in place of $f_{i,s}^{(n)}$,
successive applications of Corollary~\ref{lf:cor-node-exchange}
give
\begin{equation}\label{lf:eq-word-cartan}
 Wc=\sum_\nu h_\nu W_\nu,\qquad
 W^{\Fr}\vartheta(c)=\sum_\nu\vartheta(h_\nu)W_\nu^{\Fr}.
\end{equation}

\begin{proposition}\label{classical:positive-map}
There is a unique $\kk$-algebra homomorphism
$\Fr_Y^+:\mathscr Y_\kk^>(\mathfrak g)\to
\mathcal U_\kk^>(\mathfrak g[t])$ satisfying
\begin{equation}\label{lf:eq-positive-simple}
 \Fr_Y^+(e_{i,r}^{(a)})=
 \begin{cases}
 E_{i,r}^{(a/p)},&p\mid a,\\
 0,&p\nmid a,
 \end{cases}
 \qquad i\in I,\quad r,a\geq0.
\end{equation}
\end{proposition}

\begin{proof}
Consider a homogeneous relation
\begin{equation}\label{lf:eq-lower-product}
 \sum_\mu b_\mu W_\mu=0,\qquad
 \operatorname{wt}W_\mu=\lambda,\qquad
 z=\sum_\mu b_\mu W_\mu^{\Fr}.
\end{equation}
We prove that $z=0$ by induction on $\operatorname{ht}\lambda$.

If $\lambda=0$, all the $W_\mu$ are empty words and there
is nothing to prove. If $\lambda\notin pQ^+$, every $W_\mu$
contains a factor $e_{j,r}^{(a)}$ with $p\nmid a$, so that
$W_\mu^{\Fr}=0$ for all $\mu$.

Suppose that $\lambda\in pQ^+$ is nonzero and that
\eqref{lf:eq-relations} holds at all smaller heights.
Then $z$ is homogeneous of weight $\lambda/p$. By
Lemma~\ref{lf:lem-current-commutators} it suffices to prove
that $[z,F_{i,0}]=0$ for every $i\in I$.

Fix $i\in I$. Multiply the relation in \eqref{lf:eq-lower-product}
on the right by $f_{i,0}^{(p)}$ and apply
Lemma~\ref{lf:lem-common-expansion} to each $W_\mu$ with $s=0$
and $n=p$. In both lines of \eqref{lf:eq-word-exchange} retain
only the terms with no negative factor. These are obtained by
taking $y_\nu=1$, since every nonconstant $y_\nu$ maps either
to zero or to a nonconstant negative monomial. On the current
side their sum for $W_\mu$ is $[W_\mu^{\Fr},F_{i,0}]$ by
\eqref{lf:eq-current-bracket}.

Expand the $h_\nu$ in the Cartan PBW basis at $i$ and sum over
$\mu$ with coefficients $b_\mu$. Grouping the terms according
to the Cartan basis element $h$ on the Yangian side gives
\begin{equation}\label{lf:eq-lowering}
 \begin{aligned}
 0&=\sum_h h\Bigl(\sum_V c_{h,V}V\Bigr),\\
 [z,F_{i,0}]&=\sum_h\vartheta(h)
                        \Bigl(\sum_V c_{h,V}V^{\Fr}\Bigr),
 \end{aligned}
\end{equation}
where the $V$ are words of weight $\lambda-p\alpha_i$ by
Lemma~\ref{lf:lem-common-expansion}. The same coefficients
$c_{h,V}$ occur in both lines by linearity of $\vartheta$.

If $\lambda-p\alpha_i\notin Q^+$, both sums are empty.
Otherwise we compare coefficients in the first line of
\eqref{lf:eq-lowering}. The $h$ there are distinct Cartan
basis elements, so triangular decomposition gives a relation
$\sum_V c_{h,V}V=0$ for each $h$. Its height is
$\operatorname{ht}\lambda-p$. By induction,
$\sum_V c_{h,V}V^{\Fr}=0$ for each $h$. The second line of
\eqref{lf:eq-lowering} now gives $[z,F_{i,0}]=0$.

Since $[z,F_{i,0}]=0$ for all $i\in I$,
Lemma~\ref{lf:lem-current-commutators} implies that
$z\in\kk1$. But $z$ has nonzero weight $\lambda/p$, so
$z=0$. This completes the induction.

Thus $W\mapsto W^{\Fr}$ induces a linear map $\Fr_Y^+$ on
$\mathscr Y_\kk^>(\mathfrak g)$. Since
$(VW)^{\Fr}=V^{\Fr}W^{\Fr}$, this map is an algebra
homomorphism. Uniqueness follows from \eqref{lf:eq-positive-simple}.
\end{proof}

The anti-involution $\tau$ gives the homomorphism
$\Fr_Y^-=\tau\Fr_Y^+\tau$ on the negative part, with the
corresponding formula for $f_{i,r}^{(a)}$. The images of the divided powers of the nonsimple root
vectors can now be determined by the same argument as
in the proof of \cite[Proposition~3.7]{SH}.

\begin{corollary}\label{lf:cor-root-images}
For every $\beta\in\Delta^+$ and $r,a\geq0$, we have
\begin{equation}\label{lf:eq-root-images}
 \Fr_Y^+(e_{\beta,r}^{(a)})=
 \begin{cases}
 E_{\beta,r}^{(a/p)},&p\mid a,\\
 0,&p\nmid a,
 \end{cases}
 \qquad
 \Fr_Y^-(f_{\beta,r}^{(a)})=
 \begin{cases}
 F_{\beta,r}^{(a/p)},&p\mid a,\\
 0,&p\nmid a.
 \end{cases}
\end{equation}
In particular, both homomorphisms are surjective.
\end{corollary}

\begin{proof}
Write $\beta=\sum_j m_j\alpha_j$. In the bracket defining
$e_{\beta,r}$ in \cite[(2.15)--(2.17)]{SH}, the index $r$
is assigned to a letter $k$ occurring just once. Explicitly,
$k=\ell$ for $\beta=\varepsilon_b$ in type $B_\ell$ and for
$\beta=2\varepsilon_b$ in type $C_\ell$. In all other cases
$k$ is the first letter of the standard Lyndon word. Thus
$m_k=1$. Put $s_k=r$ and $s_j=0$ for $j\ne k$.

Let $\mathfrak n^+=\bigoplus_{\gamma\in\Delta^+}\mathfrak g_\gamma$.
In characteristic zero the assignments
\[
 E_j\longmapsto e_{j,s_j},\qquad
 E_j\longmapsto E_{j,s_j}
\]
define algebra homomorphisms from $U(\mathfrak n^+)$
to $Y^>(\mathfrak g)$ and $U(\mathfrak n^+[t])$,
respectively. For the first assignment, taking
$r_1=\cdots=r_m=s_i$ and $s=s_j$ in
\eqref{eq:prelim-serre} gives $m!$ times the ordinary
Serre relation. For the second, the Serre relations
follow from the current bracket.

By \cite[Section~1, p.~203]{KL}, the positive Kostant form
$U_R(\mathfrak g)\cap U(\mathfrak n^+)$ is generated over $R$
by the simple-root divided powers $E_j^{(m)}$. Since their
images lie in the respective integral forms, the two maps restrict
to homomorphisms over $R$. Denote their specializations by
$\sigma_Y$ and $\sigma_{\mathrm{cur}}$. We have
\begin{equation}\label{lf:eq-finite-substitution}
 \begin{aligned}
 \sigma_Y(E_j^{(m)})&=e_{j,s_j}^{(m)},&
 \sigma_Y(E_\beta^{(a)})&=e_{\beta,r}^{(a)},\\
 \sigma_{\mathrm{cur}}(E_j^{(m)})&=E_{j,s_j}^{(m)},&
 \sigma_{\mathrm{cur}}(E_\beta^{(a)})&=E_{\beta,r}^{(a)}.
 \end{aligned}
\end{equation}
For the second column, apply the two substitutions to the
normalized bracket for $E_\beta=e_{\beta,0}$. The first gives
$e_{\beta,r}$ since the normalization is independent of $r$.
The second gives $E_\beta\otimes t^{\sum_j m_js_j}=E_{\beta,r}$
by the current bracket. Taking divided powers before
specialization gives the asserted identities.

By \eqref{lf:eq-positive-simple} and
\eqref{pre:eq-finite-frobenius}, we have
\[
 \Fr_Y^+\sigma_Y(E_j^{(m)})
 =\Fr_Y^+(e_{j,s_j}^{(m)})
 =\sigma_{\mathrm{cur}}\Fr_{\mathrm{fin}}(E_j^{(m)})
\]
for all $j\in I$ and $m\geq0$. Both compositions are
algebra homomorphisms by Proposition~\ref{classical:positive-map}
and the finite-type Frobenius theorem. Since the
$E_j^{(m)}$ generate the positive part of
$\mathcal U_\kk(\mathfrak g)$, we obtain
$\Fr_Y^+\sigma_Y=\sigma_{\mathrm{cur}}\Fr_{\mathrm{fin}}$.
Applying this identity to $E_\beta^{(a)}$ and using
\eqref{lf:eq-finite-substitution} proves the first formula
in \eqref{lf:eq-root-images}. The second follows by
applying $\tau$. Surjectivity follows since the images
contain all the root divided powers.
\end{proof}

\subsection{Mixed products and the kernel}
\label{lf:subsec-mixed}

\begin{proof}[Proof of Theorem~\ref{thm:classical-Frobenius}]

\emph{Multiplicativity.}
By the triangular decomposition, the three algebra
homomorphisms $\Fr_Y^-$, $\vartheta$ and $\Fr_Y^+$
define a unique $\kk$-linear map
$\Fr_Y:\mathscr Y_\kk(\mathfrak g)
\to\mathcal U_\kk(\mathfrak g[t])$ by
\begin{equation}\label{lf:eq-triangular-map}
 \Fr_Y(yhz)=\Fr_Y^-(y)\vartheta(h)\Fr_Y^+(z),
\end{equation}
where $y\in\mathscr Y_\kk^<(\mathfrak g)$,
$h\in\mathscr H_\kk$ and
$z\in\mathscr Y_\kk^>(\mathfrak g)$.
On each rank-one subalgebra $\mathscr Y_{\kk,i}$,
the three maps agree with the corresponding restrictions
of $\Fr_i$. Hence the rank-one triangular decomposition
gives $\Fr_Y|_{\mathscr Y_{\kk,i}}=\Fr_i$.
In particular, $\Fr_Y$ satisfies
\eqref{eq:general-Fr-roots}--\eqref{eq:general-Fr-Q}.

As in the proof of \cite[Lemma~1.3]{Mathieu}, we check
compatibility with right multiplication by the simple-root
divided powers. For $a\in\mathscr Y_\kk(\mathfrak g)$,
\eqref{lf:eq-triangular-map} and the multiplicativity of
$\Fr_Y^\pm$ give
\begin{equation}\label{lf:eq-outer-factors}
 \Fr_Y(ya)=\Fr_Y^-(y)\Fr_Y(a),\qquad
 \Fr_Y(az)=\Fr_Y(a)\Fr_Y^+(z).
\end{equation}
This proves the assertion for positive divided powers.
Moreover, $\Fr_Y\tau=\tau\Fr_Y$, since
$\Fr_Y^-=\tau\Fr_Y^+\tau$ and $\tau$ fixes the
Cartan parts pointwise.

For the Cartan part we have
\begin{equation}\label{lf:eq-full-cartan}
 \Fr_Y(ac)=\Fr_Y(a)\vartheta(c),\qquad
 \Fr_Y(ca)=\vartheta(c)\Fr_Y(a)
 \qquad(c\in\mathscr H_\kk).
\end{equation}
For $c\in\mathscr H_{\kk,i}$ and a word $W$ as in
\eqref{lf:eq-word-image}, we have $\Fr_Y^+(W)=W^{\Fr}$.
Hence \eqref{lf:eq-word-cartan} and \eqref{lf:eq-triangular-map}
give
\[
 \begin{aligned}
 \Fr_Y(yhWc)
 &=\sum_\nu
   \Fr_Y^-(y)\vartheta(hh_\nu)W_\nu^{\Fr}\\
 &=\Fr_Y^-(y)\vartheta(h)
   W^{\Fr}\vartheta(c)
  =\Fr_Y(yhW)\vartheta(c).
 \end{aligned}
\]
The first identity in \eqref{lf:eq-full-cartan}
follows by iteration and linearity, since the
$\mathscr H_{\kk,i}$ generate $\mathscr H_\kk$.
Applying $\tau$ gives the second identity.

Let $f=f_{i,s}^{(n)}$. Applying \eqref{lf:eq-triangular-map}
to the expansion in Lemma~\ref{lf:lem-common-expansion}, we
obtain
\[
 \begin{aligned}
 \Fr_Y(Wf)
 &=\sum_\nu
   \Fr_Y^-(y_\nu)\vartheta(h_\nu)\Fr_Y^+(W_\nu)\\
 &=\sum_\nu
   \Fr_i(y_\nu)\vartheta(h_\nu)W_\nu^{\Fr}
  =W^{\Fr}\Fr_i(f).
 \end{aligned}
\]
By \eqref{lf:eq-outer-factors} and \eqref{lf:eq-full-cartan},
\[
 \Fr_Y(yhWf)
 =\Fr_Y^-(y)\vartheta(h)W^{\Fr}\Fr_i(f)
 =\Fr_Y(yhW)\Fr_Y(f).
\]
The products $yhW$ span $\mathscr Y_\kk(\mathfrak g)$.
Thus $\Fr_Y$ respects right multiplication by every
simple-root divided power. These generate $\mathscr Y_\kk(\mathfrak g)$,
so $\Fr_Y$ is an algebra homomorphism, uniquely determined by
\eqref{eq:general-Fr-roots}.

\smallskip

\noindent\emph{The kernel.}
Since $\Fr_Y$ kills $e_{i,r},f_{i,r}$ and
$h_{i,r}=[e_{i,r},f_{i,0}]$, we have $J\subseteq\ker\Fr_Y$.
For each $\beta\in\Delta^+$ and $r\geq0$, the root vectors
$e_{\beta,r}$ and $f_{\beta,r}$ belong to $J$ by their
definition as iterated brackets. For $x=e,f$, the identity
$a x_{\beta,r}^{(a)}=x_{\beta,r}x_{\beta,r}^{(a-1)}$
gives $x_{\beta,r}^{(a)}\in J$ whenever $p\nmid a$.

For each $i\in I$, the image under $\iota_i$ of the rank-one
ideal generated by the ordinary Drinfeld generators lies
in $J$. By the proof of Proposition~\ref{prop:rank-one-Frobenius-kernel}
and the identity $\iota_i(P_m)=d_i^{-m}P_{i,m}$, the classes of
\[
 \binom{h_{i,0}}{pb_i}\prod_{n\geq1}P_{i,pn}^{c_{i,n}}
\]
span $\pi(\mathscr H_{\kk,i})$. The images of these monomials
under $\Fr_i$ form a basis of the Cartan part at $i$ in the
current hyperalgebra. By \eqref{pre:eq-current-pbw}, taking
products over $i\in I$ gives a basis of
$\mathcal U_\kk^0(\mathfrak g[t])$.

It follows from \eqref{pre:eq-yangian-pbw} that
$\mathcal C_\kk(\mathfrak g)$ is spanned by the classes of
\[
 \prod_{\beta,r}^{\longleftarrow}f_{\beta,r}^{(pa_{\beta,r})}
 \ \prod_{i\in I}\binom{h_{i,0}}{pb_i}
 \ \prod_{i\in I,\,n\geq1}P_{i,pn}^{c_{i,n}}
 \ \prod_{\beta,r}^{\longrightarrow}e_{\beta,r}^{(pd_{\beta,r})}.
\]
By Corollary~\ref{lf:cor-root-images} and the triangular
decomposition of $\mathcal U_\kk(\mathfrak g[t])$, the images
of these products form a basis of $\mathcal U_\kk(\mathfrak g[t])$.
Thus $\Fr_Y$ induces an isomorphism
$\mathcal C_\kk(\mathfrak g)\xrightarrow{\sim}
\mathcal U_\kk(\mathfrak g[t])$.
\end{proof}

\subsection{Frobenius pullbacks and highest weight polynomials}
\label{gf:subsec-module-equivalence}

Let $V$ be a $\mathcal U_\kk(\mathfrak g[t])$-module.
We denote by $\Fr_Y^*V$ the pullback of $V$ along
$\Fr_Y$, i.e., the $\mathscr Y_\kk(\mathfrak g)$-module
with underlying vector space $V$ and action
$x\cdot v=\Fr_Y(x)v$.

\begin{corollary}\label{cor:frobenius-module-equivalence}
The functor $\Fr_Y^*$ identifies the category of modules over
$\mathcal U_\kk(\mathfrak g[t])$ with the full subcategory of
$\mathscr Y_\kk(\mathfrak g)$-modules on which $y_\kk(\mathfrak g)$
acts through its augmentation.
In particular, it induces a bijection between the isomorphism
classes of finite-dimensional simple
$\mathcal U_\kk(\mathfrak g[t])$-modules and those of
finite-dimensional simple $\mathscr Y_\kk(\mathfrak g)$-modules
annihilated by $y_+$.
\end{corollary}

\begin{proof}
A $\mathscr Y_\kk(\mathfrak g)$-module $W$ satisfies
$y_+W=0$ if and only if $JW=0$. The assertion follows
from the isomorphism
$\mathscr Y_\kk(\mathfrak g)/J\simeq
\mathcal U_\kk(\mathfrak g[t])$.
\end{proof}

Let $C_i(u)$, $i\in I$, be monic polynomials over $\kk$ of
degrees $M_i$ and put $\mathbf C=(C_i)_{i\in I}$. A module
$V$ for $\mathcal U_\kk(\mathfrak g[t])$ has polynomial highest weight
$\mathbf C$ if it is generated by a nonzero vector $v$ satisfying
\begin{equation}\label{pre:eq-current-highest-character}
 \begin{aligned}
 E_{i,r}^{(n)}v&=0,
 &\binom{H_{i,0}}b v&=\binom{M_i}b v,\\
 u^{M_i}\Lambda_i(u^{-1})v&=C_i(u)v
 \end{aligned}
\end{equation}
for all $i\in I$, $r,b\geq0$ and $n\geq1$.

Similarly, an $\mathscr Y_\kk(\mathfrak g)$-module has polynomial
highest weight $\mathbf D=(D_i)_{i\in I}$ if it is generated by a
nonzero vector $v$ satisfying
\begin{equation}\label{lf:eq-yangian-highest-character}
 \begin{aligned}
 e_{i,r}^{(n)}v&=0,
 &\binom{h_{i,0}}b v&=\binom{N_i}b v,\\
 u^{N_i}Q_i(u)v&=D_i(u)v,
 \end{aligned}
\end{equation}
where $D_i(u)$ is monic of degree $N_i$ and the indices have
the same ranges as in \eqref{pre:eq-current-highest-character}.
In both cases the binomial eigenvalues determine the degrees
of the polynomials by Lucas's congruence.

\begin{proposition}\label{prop:frobenius-simple-pullbacks}
Let $V$ be a $\mathcal U_\kk(\mathfrak g[t])$-module
generated by a nonzero vector $v$ satisfying
\eqref{pre:eq-current-highest-character}
for $\mathbf C=(C_i)_{i\in I}$.
Then $v$ is a highest weight vector of $\Fr_Y^*V$ with
polynomial highest weight
\begin{equation}\label{eq:frobenius-simple-character}
 \mathbf D=\bigl(C_i(u^p-u)\bigr)_{i\in I}.
\end{equation}
\end{proposition}

\begin{proof}
Since $\Fr_Y$
is surjective, $v$ generates $\Fr_Y^*V$. By
\eqref{eq:general-Fr-roots}, we have
$e_{i,r}^{(n)}v=0$ for all $i\in I$, $r\geq0$ and $n>0$.
Moreover, \eqref{eq:general-Fr-binomial} and
\eqref{eq:Lucas-p-multiple} give
\[
 \binom{h_{i,0}}b v
 =
 \begin{cases}
 \displaystyle\binom{M_i}{b/p}v,&p\mid b,\\
 0,&p\nmid b,
 \end{cases}
 =\binom{pM_i}b v.
\]
Recall that $w=u^p-u=u^pG(u)$. By
\eqref{eq:general-Fr-Q} and
\eqref{pre:eq-current-highest-character}, we obtain
\[
 \begin{aligned}
 u^{pM_i}Q_i(u)v
 &=u^{pM_i}G(u)^{M_i}\Lambda_i(w^{-1})v=w^{M_i}\Lambda_i(w^{-1})v
  =C_i(w)v.
 \end{aligned}
\]
Since $C_i(u^p-u)$ is monic of degree $pM_i$, the result
follows from \eqref{lf:eq-yangian-highest-character}.
\end{proof}

\bigskip
\noindent
\textbf{Acknowledgment.}
This work is supported by the National Natural 
Science Foundation of China (12401028, 12671035) and
the Natural Science Foundation of Hubei Province (2025AFB716).

\end{document}